\documentclass[10pt,twoside,fleqn,american]{article}
\usepackage[T1]{fontenc}
\usepackage[utf8]{inputenc}
\usepackage{parskip}
\usepackage{color}

\usepackage{amsmath}
\usepackage{amsthm}
\usepackage{amssymb}
\usepackage{graphicx}
\usepackage[a4paper, left=2.5cm, right=2.5cm, top=2.5cm, bottom=3cm]{geometry}
\usepackage[numbers]{natbib}
\usepackage{babel}

\begin{document}
\title{%
\begin{minipage}[t][1\totalheight][b]{0.6\columnwidth}%
\textbf{Solving Optimal PDE}\\
\textbf{Control Problems Using }\\
\textbf{COMSOL Multiphysics}%
\end{minipage} \hfill %
\begin{minipage}[t][1\totalheight][b]{0.3\columnwidth}%
\begin{flushright}
\includegraphics[width=1\textwidth]{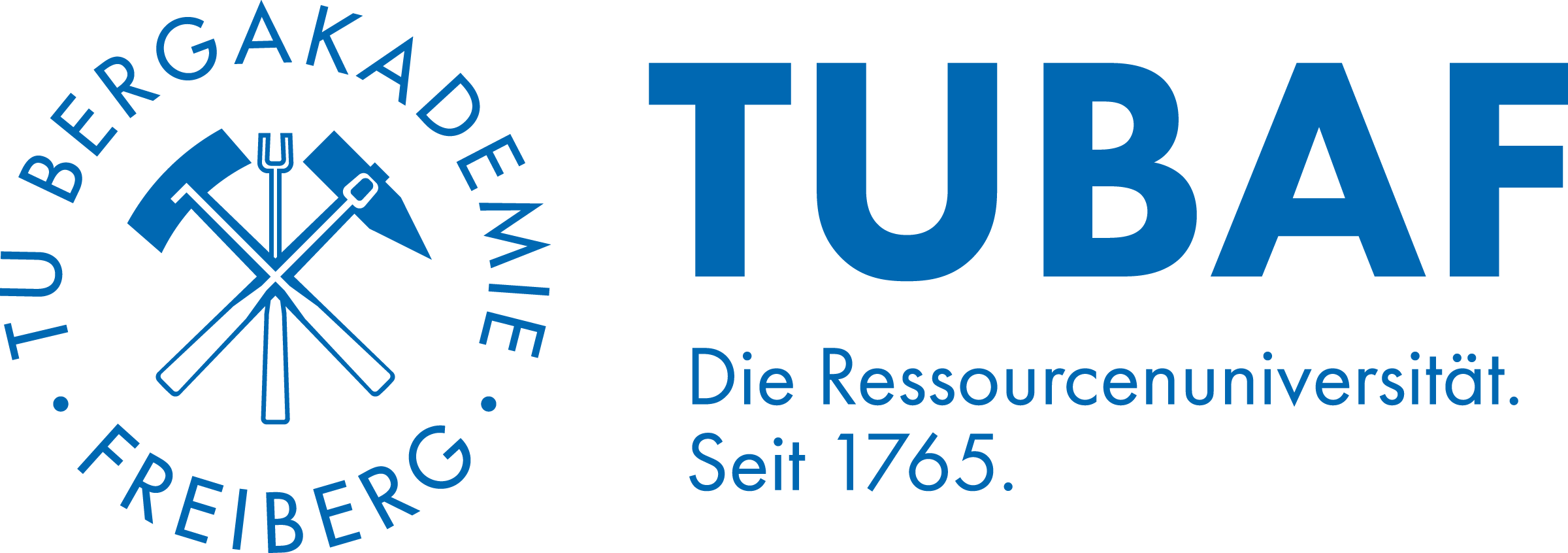}
\par\end{flushright}%
\end{minipage}}
\author{Sebastian Aland\thanks{Technische Universität Bergakademie Freiberg,
Institut für Numerische Mathematik und Optimierung.} \and Uwe B.
Prüfert\footnotemark[1]\and Lucas D. Wittwer\footnotemark[1]}
\date{\today }

\maketitle
~
\begin{abstract}
This paper presents a numerical approach for solving optimal control
problems governed by linear elliptic PDEs with controls residing in
the Sobolev space $H^{1}(\Omega)$, implemented using COMSOL Multiphysics.
To this end, we employ an optimize-then-discretize (or indirect) approach,
adapting established optimality systems from the literature. While
optimal control problems with $L^{2}$-controls are extensively studied,
the case of higher-order Sobolev spaces (such as $H^{1}(\Omega)$)
remains challenging and is a subject of ongoing research. The numerical
treatment of these problems is notably complex: it requires the simultaneous
solution of three coupled elliptic PDEs instead of two, and necessitates
handling non-differentiable penalty terms in the presence of control
constraints. We demonstrate how such systems can be effectively modeled
and solved within COMSOL Multiphysics.
\[
\]
\end{abstract}
\thispagestyle{empty}

\section{Introduction\label{sec:Introduction}}

Optimal PDE control deals with the optimization of processes governed
by partial differential equations (PDEs). Such phenomena appear across
a wide range of disciplines, including engineering, the natural sciences,
economics, and the social sciences. Examples range from growth processes
and crowd dynamics to fluid flow in pipes, chemical and biological
reactions, and heat and mass transfer.

In addition to modeling and simulation, optimization, monitoring,
and control are essential goals when investigating such processes.
In engineering and applied sciences, the objective is rarely just
to find a feasible solution, but rather to determine the optimal one.

Today’s advanced computing power, combined with high-performance numerical
software, allows such optimizations to be carried out not only for
academic toy problems, but also for real-world applications. However,
optimal control is significantly more complex than pure simulation.
The primary reason is that optimal control tasks require satisfying
not only the underlying differential equations, but also explicit
constraints on the control and/or state variables.

Mathematically, the field of optimal control is rooted in optimization
within infinite-dimensional function spaces. In general, the task
involves analyzing and solving optimization problems for a cost functional
$j(w,v)\to\min$, which depends on both a control $w\in W$ and a
state variable $v\in V$, where $W$ and $V$ are function spaces.

The control variable (or simply control) $w$ acts as a parameter
in the partial differential equation---such as an inhomogeneity,
a source term, or boundary values. The state variable $v$ represents
the solution of the PDE, meaning that state and control are intrinsically
coupled through the equation. Abstractly, this relationship can be
written as $Av=Bw$, where $A$ and $B$ are appropriate operators.

Incorporating inequality constraints on the control leads to an additional
condition of the form $C(w)>0$ via an operator $C$.

The optimal PDE control problem can thus be stated as:

\begin{align*}
j(v,w) & \to\min\\
\text{subject to }\,\,\,\,\,\,\,\,\,Av & =Bw\\
\text{and}\,\,\,\,\,\,C(w) & >0.
\end{align*}
Because state and control are coupled through differential equations,
fundamental questions regarding the existence and uniqueness of solutions,
as well as their numerical treatment, play a crucial role in optimal
control.When solving such problems numerically, two main paradigms
exist. One approach is the direct method (discretize-then-optimize),
where the entire problem---including the objective function, the
PDE, and the constraints---is discretized using, for instance, the
Finite Element Method (FEM), and the resulting finite-dimensional
programming problem is solved directly.

In contrast, the indirect method (optimize-then-discretize) first
derives the optimality conditions in infinite-dimensional function
spaces and subsequently discretizes these conditions before solving
the resulting systems with suitable numerical solvers. In this article,
we adopt the indirect approach.

While the theoretical derivation of these optimality conditions involves
notable mathematical subtleties regarding the conditions that the
pair $(v,w)$ must satisfy, the resulting characterization can ultimately
be formulated as a system of coupled partial differential equations,
potentially supplemented by algebraic equations.

To solve these systems, one can leverage software specialized in simulating
PDE-based phenomena. For this article, we have chosen COMSOL Multiphysics,
though any software capable of handling coupled PDE systems is suitable.
Since our primary focus is on solving optimal PDE control problems,
we restrict our presentation of the mathematical theory to the extent
necessary for the reader to understand the concrete form of the optimality
conditions.

The remainder of this article is organized as follows. In Section
\ref{sec:Problem-Setting-and-Notations}, the general optimal control
problem is formulated. We consider a relatively simple differential
equation, shifting the main challenge to the function spaces in which
the control is chosen. Rather than deriving the optimality conditions
from scratch, we refer the reader to the relevant literature. Section
\ref{sec:Examples} presents the implementation of several concrete
examples, while Section \ref{sec:Conclusion-and-outlook} concludes
the paper with a discussion and an outlook on possible extensions.

For more in-depth studies, the reader will find an excellent introduction
to deriving optimality conditions for model problems of optimal PDE
control in \citep{Troeltzsch2010}. Further examples and applications
can be found in \citep{Hinze2009}. Moreover, the benchmark examples
presented in this paper stem from a series of previous works by the
authors \citep{Deng2019,Deng2019a,Clason2020}, where they were originally
solved using a custom MATLAB-based framework (OOPDE). Consequently,
interested readers can directly compare the COMSOL Multiphysics implementation
discussed here with those alternative MATLAB-based results.

\section{Problem Setting and Notations\label{sec:Problem-Setting-and-Notations}}

\subsection{General Problem Setting\label{subsec:Problem-Setting}}

Let $V$ and $W$ be Sobolev spaces. The general problem of optimal
PDE control can be stated as:
\begin{equation}
\min_{v\in V,w\in W}j(v,w)\label{eq:objectiveGeneral}
\end{equation}
subject to:
\begin{equation}
Av=Bw,\label{eq:equalityConstraintOperator}
\end{equation}
where in (\ref{eq:objectiveGeneral}), $j:V\times W\to\mathbb{R}_{+}$
is the objective (or cost) function, and (\ref{eq:equalityConstraintOperator})
represents the operator equation incorporating the PDE constraint.
The function $v$ denotes the state, and $w$ represents the control.
In this paper, we define the objective function as:
\begin{equation}
j(v,w):=\frac{1}{2}\Vert v-v_{d}\Vert{}^{2}_{V}+\frac{\lambda}{2}\Vert w-w_{d}\Vert{}^{2}_{W}.\label{eq:objectiveNorms}
\end{equation}
The parameter $\lambda>0$ is the Tikhonov regularization parameter,
which ensures that the control $w$ belongs to the space $W$. Let
$V,W\subseteq L^{2}(\Omega)$. The functions $v_{d}\in V$ and $w_{d}\in W$
represent the desired state and the desired control, respectively
(note that either or both of these functions may be identically zero).
Naturally, (\ref{eq:objectiveNorms}) measures the distance between
the control and its desired profile, as well as between the state
and its target, evaluated with respect to the norms of the function
spaces $V$ and $W$. We will specify these spaces in detail later.

The PDE constraint is chosen in this paper as:
\begin{equation}
\int_{\Omega}(c\nabla v)\cdot\nabla\phi+av\phi\,\mathrm{d}x=\int_{\Omega}w\phi\,\mathrm{d}x+\int_{\Gamma}g\phi\,\mathrm{d}s\quad\text{for all }\phi\in H^{1}(\Omega)\text{ and }v\in V,w\in W,\label{eq:PDEWeak}
\end{equation}
where $\phi$ is a test function. Equation(\ref{eq:PDEWeak})
is the weak formulation of the linear elliptic PDE:
\begin{equation}
\begin{aligned}-\nabla\cdot(c\nabla v)+av & =w &  & \text{in }\Omega,\\
\mathbf{n}\cdot(c\nabla v) & =g &  & \text{on }\Gamma.
\end{aligned}
\label{eq:PDEstrong}
\end{equation}
The set $\Omega\subset\mathbb{R}^{d}$ ($d=2,3$) is assumed to be
bounded with boundary $\Gamma\subset\mathbb{R}^{d}$, and $\mathbf{n}\in\mathbb{R}^{d}$
denotes the outward unit normal vector along $\Gamma$.

Assuming standard regularity for the coefficient functions $a,c,g$
and the boundary $\Gamma$, the unique solution satisfies $v\in H^{1}(\Omega)\subset L^{2}(\Omega)$
(see, e.g., \citep{Troeltzsch2010} or standard literature on weak
solutions of PDEs such as \citep{Evans1998}).

Important Note: We consistently choose $V=L^{2}(\Omega)$ in this
work, even though the state $v$ actually resides in the smoother
space $H^{1}(\Omega)$. There are two primary reasons for this. First,
if $v_{d}\in L^{2}(\Omega)$, the difference $v-v_{d}$ remains in
$L^{2}(\Omega)$ rather than $H^{1}(\Omega)$. Second, this choice
avoids a well-known mathematical pitfall: had we chosen $V=H^{1}(\Omega)$
for an $H^{1}$-valued desired state $v_{d}$, we would be forced
to deal with the dual product of $H^{1}(\Omega)$ and its dual space
$H^{1}(\Omega)^{*}$, which is highly irregular. Remaining in $L^{2}(\Omega)$
allows us to safely use the standard $L^{2}$-inner product instead.

While simulation software and engineering applications typically rely
on the strong form (\ref{eq:PDEstrong}), we will formulate our considerations
using the weak form (\ref{eq:PDEWeak}) while keeping the strong form
in mind.

Furthermore, we may impose constraints on the control, such as box-type
constraints:
\begin{equation}
w-\underline{w}\ge0\text{ and }\bar{w}-w\ge0\quad\text{almost everywhere in }\Omega,\label{eq:BOXConstraintControl}
\end{equation}
or box-type constraints on the gradient of the control:
\begin{equation}
\boldsymbol{b}\cdot\nabla w-\underline{w}\ge0\text{ and }\bar{w}-\boldsymbol{b}\cdot\nabla w\ge0\quad\text{almost everywhere in }\Omega.\label{eq:BOXConstraintControlGradient}
\end{equation}
The motivation for considering these specific types of control constraints
is practical. While constraints of type (\ref{eq:BOXConstraintControl})
limit available resources, choosing $w\in L^{2}(\Omega)$ allows the
source term to be discontinuous---a property that is generally impossible
or extremely difficult to realize in physical applications. In contrast,
type (\ref{eq:BOXConstraintControlGradient}) imposes a constraint
on the gradient, requiring the control to be at least weakly differentiable,
which yields physically smoother profiles that can be approximated
in practice. As a simple, concrete example, consider heating a flat
plate using a gas burner: such a device cannot physically generate
discontinuous heat profiles, whereas optimal profiles constrained
via the gradient can be approximated much better. Moreover, gradient
constraints on the control play a crucial role in optimal control
problems with complementarity constraints (see, e.g., \citep{Clason2020,Deng2019a}).

Let us now specify the function spaces $V$ and $W$. For case (\ref{eq:BOXConstraintControl}),
we can simply choose $W=L^{2}(\Omega)$. For case (\ref{eq:BOXConstraintControlGradient}),
however, we must require $w\in H^{1}(\Omega)$ to ensure the gradient
constraint is well-defined, meaning $W=H^{1}(\Omega)$ and consequently
$w_{d}\in H^{1}(\Omega)$ as well. In the subsequent section, we discuss
the consequences of this choice for deriving the optimality conditions,
as the resulting challenges require considerable effort to overcome
(details and references will follow).

The objective function in form (\ref{eq:objectiveNorms})---incorporating
the term $\frac{\lambda}{2}\Vert{}w-w_{d}\Vert{}^{2}_{W}$---acts
as a balance between achieving a close approximation of the desired
state and limiting control costs. At the same time, it mathematically
guarantees that the control $w$ resides in $W$ and the state $v$
in $V$.

Since $H^{1}(\Omega)\subset L^{2}(\Omega)$, and under mild assumptions
on the coefficients $c,a,g$ and the domain boundary $\Gamma$, the
PDE admits a unique solution $v\in H^{1}(\Omega)\subset L^{2}(\Omega)$.
Thus, we are free to choose either $W=L^{2}(\Omega)$ or $W=H^{1}(\Omega)$,
combined with $V=L^{2}(\Omega)$. For the underlying assumptions and
proofs, we refer the reader to \citep{Troeltzsch2010} and \citep{Evans1998}.

\subsection{Getting Optimality Conditions in a Nutshell\label{subsec:Optimality-conditions-in-a-nutshell}}

In this section, we outline some of the theoretical challenges and
their solutions that arise when deriving optimality conditions.

In standard textbooks such as \citep{Troeltzsch2010}, controls are
typically chosen from $W=L^{2}(\Omega)$. However, certain applications
require higher regularity. For instance, when modeling constraints
on the control gradient (such as in Eq. (\ref{eq:BOXConstraintControlGradient})),
controls residing in $H^{1}(\Omega)$ are required, which frequently
arises in optimal control problems with complementarity constraints
\citep{Clason2020,Deng2019a}. Since $H^{1}(\Omega)\subset L^{2}(\Omega)$,
the existence of a unique solution for the PDE constraint follows
automatically from standard existence theorems \citep{Troeltzsch2010}.

However, utilizing a more regular control space introduces theoretical
and numerical difficulties. To illustrate this, let us follow \citep{Troeltzsch2010}
and derive the optimality conditions for the standard case $V=W=L^{2}(\Omega)$.

We introduce a solution operator $S:L^{2}(\Omega)\to H^{1}(\Omega)\hookrightarrow L^{2}(\Omega)$,
which maps a control $w$ to the state $v$ embedded in $L^{2}(\Omega)$.
Denoting the standard $L^{2}$-inner product as:
\[
(\phi,\psi)_{L^{2}(\Omega)}=\int_{\Omega}\phi\psi\,\mathrm{d}x,\quad\Vert{}\phi\Vert{}^{2}_{L^{2}(\Omega)}=(\phi,\phi)_{L^{2}(\Omega)},
\]
we can write the problem (\ref{eq:objectiveNorms})--(\ref{eq:PDEWeak})
from the previous section in the state-reduced form:
\[
\tilde{j}(w):=j(Sw,w)=\frac{1}{2}\Vert{}Sw-v_{d}\Vert{}^{2}_{L^{2}(\Omega)}+\frac{\lambda}{2}\Vert{}w-w_{d}\Vert{}^{2}_{L^{2}(\Omega)},
\]
where the PDE constraint is implicitly embedded via the operator $S$.
Let $W_{ad}\subset W$ denote the space of all feasible controls:
\[
W_{ad}=\{w\in W:w-\underline{w}\ge0\text{ and }\,\bar{w}-w\ge0\text{ almost everywhere in }\Omega\},
\]
representing all functions in $L^{2}(\Omega)$ satisfying the box
constraints (\ref{eq:BOXConstraintControl}). A formal calculation
of the first-order derivative yields the variational inequality:
\[
(S^{\star}(S\bar{w}-v_{d})+\lambda(\bar{w}-w_{d}),w-\bar{w})_{L^{2}(\Omega)}\ge0\quad\text{for all }w\in W_{ad}\subset L^{2}(\Omega),
\]
as the necessary---and due to convexity of $\tilde{j}$, also sufficient---optimality
condition. Here, $S^{\star}$ denotes the adjoint operator of $S$
with respect to $W$.

For the elliptic PDE constraints considered here with $V=W=L^{2}(\Omega)$,
the operator $S$ is self-adjoint ($S^{\star}=S$). Setting $p=S(S\bar{w}-v_{d})$
suggests that $p$ satisfies a PDE of the same type as the state equation.
This justifies calling $p$ the adjoint state. Inserting this into
the optimality condition yields the system:
\begin{equation}
\begin{aligned}(p+\lambda(\bar{w}-w_{d}),w-\bar{w})_{L^{2}(\Omega)} & \ge0\quad\text{for all }w\in W_{ad}\subset L^{2}(\Omega),\\
p & =S(S\bar{w}-v_{d}).
\end{aligned}
\label{eq:variationalIneq}
\end{equation}
By evaluating inequality (\ref{eq:variationalIneq}) pointwise almost
everywhere in $\Omega$, we can explicitly solve for $w$ using $v=Sw$.
This leads directly to the well-known optimality system consisting
of two coupled elliptic PDEs and a pointwise algebraic relation. For
our model problem with box constraints, this reads in strong form
as:
\begin{equation}
\left.\begin{aligned}-\nabla\cdot(c\nabla v)+av & =w &  & \text{in }\Omega,\\
\mathbf{n}\cdot(c\nabla v) & =g &  & \text{on }\Gamma,
\end{aligned}
\right\} \label{eq:SystemStrongV}
\end{equation}
\begin{equation}
w-\max\left(\underline{w},\min\left(-\frac{1}{\lambda}p+w_{d},\bar{w}\right)\right)=0\quad\text{almost everywhere in }\Omega,\label{eq:SystemStrongProjection}
\end{equation}
\begin{equation}
\left.\begin{aligned}-\nabla\cdot(c\nabla p)+ap & =v-v_{d} &  & \text{in }\Omega,\\
\mathbf{n}\cdot(c\nabla p) & =0 &  & \text{on }\Gamma.
\end{aligned}
\right\} \label{eq:SystemStrongP}
\end{equation}
Note that while the state equation (\ref{eq:SystemStrongV}) easily
accommodates general non-homogeneous boundary conditions (such as
a prescribed flux $g$ on $\Gamma$), the adjoint equation (\ref{eq:SystemStrongP})
naturally features a homogeneous boundary condition. This is a direct
consequence of the formal Lagrangian derivation, and it is a crucial
detail that must be carefully respected during the setup of the physics
interfaces in COMSOL.

For further details, we refer to \citep{Troeltzsch2010}. Such optimality
conditions can be implemented straightforwardly in simulation software
(see, e.g.,\citep{Yilmaz2011,Neitzel2009} ). For the numerical realization
of the pointwise projection (via min/max-functions in Eq. (\ref{eq:SystemStrongProjection})),
we refer to \citep{Neitzel2011}.

However, this clean approach relies heavily on the properties of $L^{2}(\Omega)$
and breaks down for higher-order control spaces like $w\in H^{1}(\Omega)$.
In that case, the solution operator is defined as $S:H^{1}(\Omega)\hookrightarrow L^{2}(\Omega)\to H^{1}(\Omega)\hookrightarrow L^{2}(\Omega)$
(mapping the control into $L^{2}$, solving for an $H^{1}$-state,
and embedding it back into $L^{2}$). This operator is not self-adjoint,
and worse, its adjoint operator maps:
\[
S^{\star}:L^{2}(\Omega)\to H^{1}(\Omega)^{\ast},
\]
where $H^{1}(\Omega)^{\ast}$ is the dual space of $H^{1}(\Omega)$.
While $H^{1}(\Omega)$ consists of functions with weak derivatives,
$H^{1}(\Omega)^{\ast}$ also contains Schwartz distributions (generalized
functions). Although $H^{1}(\Omega)\subset H^{1}(\Omega)^{\ast}$
holds formally, this cannot be directly exploited to justify a standard
finite element discretization.

Fortunately, with additional effort and specific restrictions, optimality
conditions can still be proven for $W=H^{1}(\Omega)$ and gradient-constrained
controls (see \citep{Deng2019a,Deng2019}). The key idea is to use
penalty methods to incorporate constraints directly into the objective
functional. Integral-based penalty methods are a powerful tool for
enforcing constraints both theoretically and practically: they integrate
smoothly into weak formulations and manifest within the optimality
systems as natural source terms for the PDEs, as we will demonstrate
later.

Since this paper targets practical users rather than pure mathematicians,
we omit further measure-theoretic details. The main takeaway of this
section is that optimality conditions can be formulated as systems
of equations that standard simulation software can readily handle.
Interested readers can find comprehensive details in \citep{Clason2020,Deng2019,Deng2019a}.

\section{Examples\label{sec:Examples}}

\paragraph{Implementation Details in COMSOL Multiphysics}

To solve the coupled optimality systems (consisting of the state $v$,
the control $w$, and the adjoint state $p$), we utilize COMSOL’s
Coefficient Form PDE interface. In practice, this can be realized
in one of two ways depending on user preference:
\begin{enumerate}
\item As a single vector-valued PDE interface with three dependent variables
$\mathbf{u}=[v,w,p]^{\top}$, or
\item As three individual scalar PDE interfaces (one for each variable),
mutually coupled via source terms and coefficient expressions.
\end{enumerate}
Non-linear penalty expressions---such as the pointwise $\max$-functions
used for box constraints---are entered directly into the source term
vector $\mathbf{f}$ using COMSOL's built-in mathematical operators
(e.g., \texttt{max(0, ...)}).

For tensor-valued diffusion coefficients (required for the directional
gradient constraints in Section \ref{prob:P4}), the matrix entries
$c_{ij}$ are defined directly within the symmetric or general matrix
inputs of the $\mathbf{c}$-tensor in the physics node settings. Finally,
the Parametric Sweep study node is attached to automate the path-following
sequence by sequentially updating the penalty parameter $\gamma_{k}$
and using the previous step's solution as the initial guess for the
internal (semi-smooth) Newton solver.

\subsection{Example Class 1: Control from $H^{1}(\Omega)$ and Box Control Constraints
for the Control\label{prob:P3}}

\paragraph{Problem setting and optimality system}

The setup of our first example was taken from \citep{Deng2019}. It
serves as a standard benchmark for an optimal control problem, with
the key distinction of using $H^{1}(\Omega)$ as the control space.

For a given bounded domain $\Omega\subset\mathbb{R}^{2}$ with boundary
$\Gamma$ we consider the elliptic optimal control problem 
\[
\min_{v\in L^{2}(\Omega),w\in H^{1}(\Omega)}j(v,w)
\]
 with the objective function:
\begin{equation}
j(v,w):=\tfrac{1}{2}\|v-v_{d}\|^2_{L^{2}(\Omega)}+\tfrac{\lambda}{2}\|w-w_{d}\|^{2}_{H^{1}(\Omega)}\,,\label{eq:objective-h1}
\end{equation}
subject to:
\begin{equation}
\left.\begin{aligned}-\nabla\cdot\nabla v+v & \,=\,w & \text{on }\Omega,\\
\mathbf{n}\cdot\nabla v & \,=\,0 & \text{on }\Gamma,
\end{aligned}
\right\} \label{eq:h1-problem}
\end{equation}
and:
\begin{equation}
w-\underline{w}\ge0\,\text{ and }\overline{w}-w\ge0\text{ almost everywhere in }\Omega.\label{eq:box-h1-control}
\end{equation}
This corresponds to the objective function from Section 2 with the
PDE (\ref{eq:PDEstrong}) for $c=1$, $a=1$, $g=0$ and the constraint
defined in Section \ref{subsec:Problem-Setting}. The control space
 is $W=H^{1}(\Omega)$, and since $v\in H^{1}(\Omega)\subset L^{2}(\Omega),$
we chose $V=L^{2}(\Omega)$.

The main challenge in handling box constraints for controls from $H^{1}(\Omega)$---compared
to $w\in L^{2}(\Omega)$---is that the pointwise projection formula
is no longer valid (see the discussion in Section \ref{subsec:Optimality-conditions-in-a-nutshell}).

To circumvent this problem, the control constraints (\ref{eq:box-h1-control})
are incorporated into the objective function (\ref{eq:objective-h1})
via a suitable penalty term. Here we use a term that penalizes constraint
violations with respect to the $L^{2}(\Omega)$ product :
\[
\mathcal{P}_{\gamma}(w)=\tfrac{\gamma}{2}\|\max\{0,\underline{w}-w\}\|{}^{2}_{L^{2}(\Omega)}+\tfrac{\gamma}{2}\big\Vert\max\{0,w-\overline{w}\}\big\Vert^{2}_{L^{2}(\Omega)}\,,
\]
where $\gamma\ge0$ is a real-valued (penalty) parameter. Small values
of $\gamma$ results in weak penalization, and setting $\gamma=0$
yields the unconstrained problem. 

The penalized surrogate problem of interest is then given by: 
\[
\min_{v\in L^{2}(\Omega),w\in H^{1}(\Omega)}j^{\gamma}_{p}(v,w)
\]
with
\begin{align}
j^{\gamma}_{p}(v,w) & :=\tfrac{1}{2}\|v-v_{d}\|^{2}_{L^{2}(\Omega)}+\tfrac{\lambda}{2}\|w-w_{d}\|{}^{2}_{H^{1}(\Omega)}\nonumber \\
 & \,\,\,\,\,\,\,\,+\tfrac{\gamma}{2}\|\max\{0,\underline{w}-w\}\|{}^{2}_{L^{2}(\Omega)}+\tfrac{\gamma}{2}\big\Vert\max\{0,w-\overline{w}\}\big\Vert^{2}_{L^{2}(\Omega)}\label{eq:surrogate-problem}
\end{align}
subject to the PDE (\ref{eq:h1-problem}), where the cases $\underline{w}=-\infty$
and $\overline{w}=\infty$ are formally also included.

To emphasize the dependence of the control from the penalty parameter,
we denote the solution of the surrogate problem by $w_{\gamma}$.
It can be shown that $w_{\gamma}\to\bar{w}$ as $\gamma\to\infty$, see
\citep{Deng2019}. Since the state and the adjoint variable also depends
on $\gamma$, we denote them by $v_{\gamma}$ and $p_{\gamma}$, respectively.

The optimality system for (\ref{eq:surrogate-problem}) has been derived
in \citep{Deng2019}, Proposition 4.5. A control $w_{\gamma}$ is
optimal if, together  with the state $v_{\gamma}$ and the adjoint
state $p_{\gamma}$ it satisfies the following system for fixed $\gamma\ge0$:

\begin{align}
\left.\begin{aligned}-\nabla\cdot\nabla p_{\gamma}+p_{\gamma} & \,=\,v_{\gamma}-v_{d} & \,\,\,\,\,\text{in }\Omega,\\
\vec{\mathbf{n}}\cdot\nabla p_{\gamma} & \,=\,0 & \text{on }\Gamma,
\end{aligned}
\right\} \label{eq:adjoint}
\end{align}

\begin{align}
\left.\begin{array}{rclr}
\lambda\langle w_{\gamma}-w_{d},h\rangle_{H^{1}(\Omega)}+\langle p_{\gamma},h\rangle_{L^{2}(\Omega)} & \\
-\gamma\langle\max\{0,\underline{w}-w_{\gamma}\},h\rangle_{L^{2}(\Omega)} & \\
+\gamma\langle\max\{0,w_{\gamma}-\overline{w}\},h\rangle_{L^{2}(\Omega)} & = & 0 & \,\,\,\,\text{ for all }h\in H^{1}(\Omega),
\end{array}\right\} \label{eq:gradient}
\end{align}

\begin{align}
\left.\begin{array}{rclr}
-\nabla\cdot\nabla v_{\gamma}+v_{\gamma} & = & w_{\gamma} & \,\,\,\,\text{in }\Omega\\
\boldsymbol{n}\cdot\nabla v_{\gamma} & = & 0 & \text{on }\Gamma
\end{array}\right\} \label{eq:state}
\end{align}
The PDEs (\ref{eq:adjoint}) and (\ref{eq:state}) are understood
in their weak form. To reveal the underlying differential structure
of equation (\ref{eq:gradient}), we rewrite the $H^{1}$-inner product
as $L^{2}$-inner products. We obtain
\begin{align}
\lambda\langle w-w_{d},h\rangle_{H^{1}(\Omega)} & =\lambda\langle\nabla(w-w_{d}),\nabla h\rangle_{L^{2}(\Omega)}+\lambda\langle(w-w_{d}),h\rangle_{L^{2}(\Omega)}\nonumber \\
 & =\lambda\langle\nabla w,\nabla h\rangle{}_{L^{2}(\Omega)}+\lambda\langle w,h\rangle_{L^{2}(\Omega)}-\lambda\langle\nabla w_{d},\nabla h\rangle_{L^{2}(\Omega)}-\lambda\langle w_{d},h\rangle_{L^{2}(\Omega)}\label{eq:pde-for-control}
\end{align}
\textrm{for all $h\in H^{1}(\Omega)$.} Equation (\ref{eq:pde-for-control})
can be interpreted as the weak form of a PDE for the control variable
$w$, given by:
\begin{align*}
-\nabla\cdot\nabla w+w-\gamma\max\{0,\underline{w}-w\}+\gamma\max\{0,w-\overline{w}\} & =-\frac{1}{\lambda}p-\nabla\cdot\nabla w_{d}+w_{d}\,\,\,\,\,\text{in }\Omega\\
\boldsymbol{n}\cdot\nabla w & =0\,\,\,\,\,\,\,\,\,\,\,\,\,\,\,\,\,\,\,\,\,\,\,\,\,\,\,\,\,\,\,\,\,\,\,\,\,\,\,\,\,\,\,\,\,\,\,\,\,\,\,\,\,\,\,\,\text{ on }\Gamma\,.
\end{align*}
 Finally, we arrive at the following coupled non-linear system of
elliptic PDEs:

\begin{equation}
\left.\begin{aligned}-\nabla\cdot\nabla p+p & \,=\,v-v_{\text{d}} & \text{in }\Omega\\
\boldsymbol{n}\cdot\nabla p & \,=\,0 & \text{ on }\Gamma\\
-\nabla\cdot\nabla w+w-\gamma\max\{0,\underline{w}-w\}+\gamma\max\{0,w-\overline{w}\} & \,=-\frac{1}{\lambda}p-\nabla\cdot\nabla w_{d}+w_{d} & \text{in }\Omega\\
\boldsymbol{n}\cdot\nabla w & \,=\,0 & \text{in }\Omega\\
-\nabla\cdot\nabla v+v\, & \,=\,w_{\gamma} & \text{in }\Omega\\
\mathbf{n}\cdot\nabla v\, & \,=\,0 & \text{on }\Gamma
\end{aligned}
\right\} \label{eq:surrogate-optimality-system}
\end{equation}

Note that the $\max$- function is non-differentiable, and that the
solutions to the surrogate problem approximate the solutions of problem
(\ref{eq:objective-h1})--(\ref{eq:box-h1-control}).

\paragraph{Solving the optimal control problem numerically}

COMSOL's \emph{Coefficient Form PDE} physics node implements the generic
equation:
\[
e_{a}\frac{\partial^{2}\mathbf{u}}{\partial t^{2}}+d_{a}\frac{\partial\mathbf{u}}{\partial t}+\nabla\cdot\left(-c\nabla\mathbf{u}-\alpha\mathbf{u}+\boldsymbol{\gamma}\right)+\boldsymbol{\beta}\cdot\nabla\mathbf{u}+a\mathbf{u}=\boldsymbol{f},
\]
where $\mathbf{u}$ represents the vector of solution functions and
$\boldsymbol{f}$ is a source vector.

The coefficients can be specified in various ways (see the COMSOL
manual and online help). For our problem class, we set $e_{a}=0$,
$d_{a}=0$, $\alpha=0$, $\gamma=0$, and $\beta=0$, leaving a system
of elliptic PDEs. The independent variables are named $x,$ and
$y$.

We define the components of $\boldsymbol{u}$ as $\boldsymbol{u}=[v,w,p]^{\top}$.
Note that $c$ is in general a matrix of dimension $(d\cdot n)\times(d\cdot n)$,
or a scalar positive number.

Since the optimality conditions form a nonlinearly coupled system
of elliptic PDE, we must employ a suitable solver, such as a (semi-smooth)
Newton methods.

However, when relying on black-box solvers, we have limited insight
into internal details and must trust in proper convergence. A key
challenge when using Newton methods is finding a suitable initial
guess---ideally close to the solution within the radius of quadratic
convergence and feasible with respect to the constraints.

We have two options:
\begin{enumerate}
\item Choose a simple initial guess (e.g., $\mathbf{u}=0$) and a small
parameter $0<\gamma\ll1$, hoping that the nonlinear solver will converge
directly.
\item Use a path-following algorithm to construct a sequence of surrogate
problems converging toward the target problem.
\end{enumerate}
To implement path-following, one first solves the unconstrained problem
(without pointwise constraints by setting the penalty parameter to
zero). Then, a sequence of penalty parameters $\gamma_{k}$ with $\gamma_{k}\to\infty$
for $k\to\infty$ is defined, solving the surrogate problem at each
step using the solution $\mathbf{u}_{k-1}$ from the previous step
as the initial guess:
\begin{itemize}
\item Set $k=0$, $s>1$.
\item Solve the unconstrained problem ($\gamma_{0}=0$) by a linear solver.
\item Set $k=k+1,$ $\gamma_{1}>0$ .
\item Repeat until convergence
\begin{itemize}
\item solve (\ref{eq:surrogate-optimality-system}) by semi-smooth Newton
method, utilizing $u_{k-1}$ as initial guess.
\item Set $k=k+1$, $\gamma_{k}=s\gamma_{k-1}$.
\end{itemize}
\end{itemize}
For the path-following in COMSOL, we use the \emph{Parameteric Sweep
Node} This feature is ideal for \textquotedbl ramping up\textquotedbl{}
challenging or ill-conditioned problems to transition smoothly from
an unconstrained situation into a constrained one. We define a set
of parameters $\gamma_{k}=10^{k}$ for $k=1,2,3,\dots,6$.

\paragraph{Examples}

\begin{figure}[t]
\includegraphics[width=5cm]{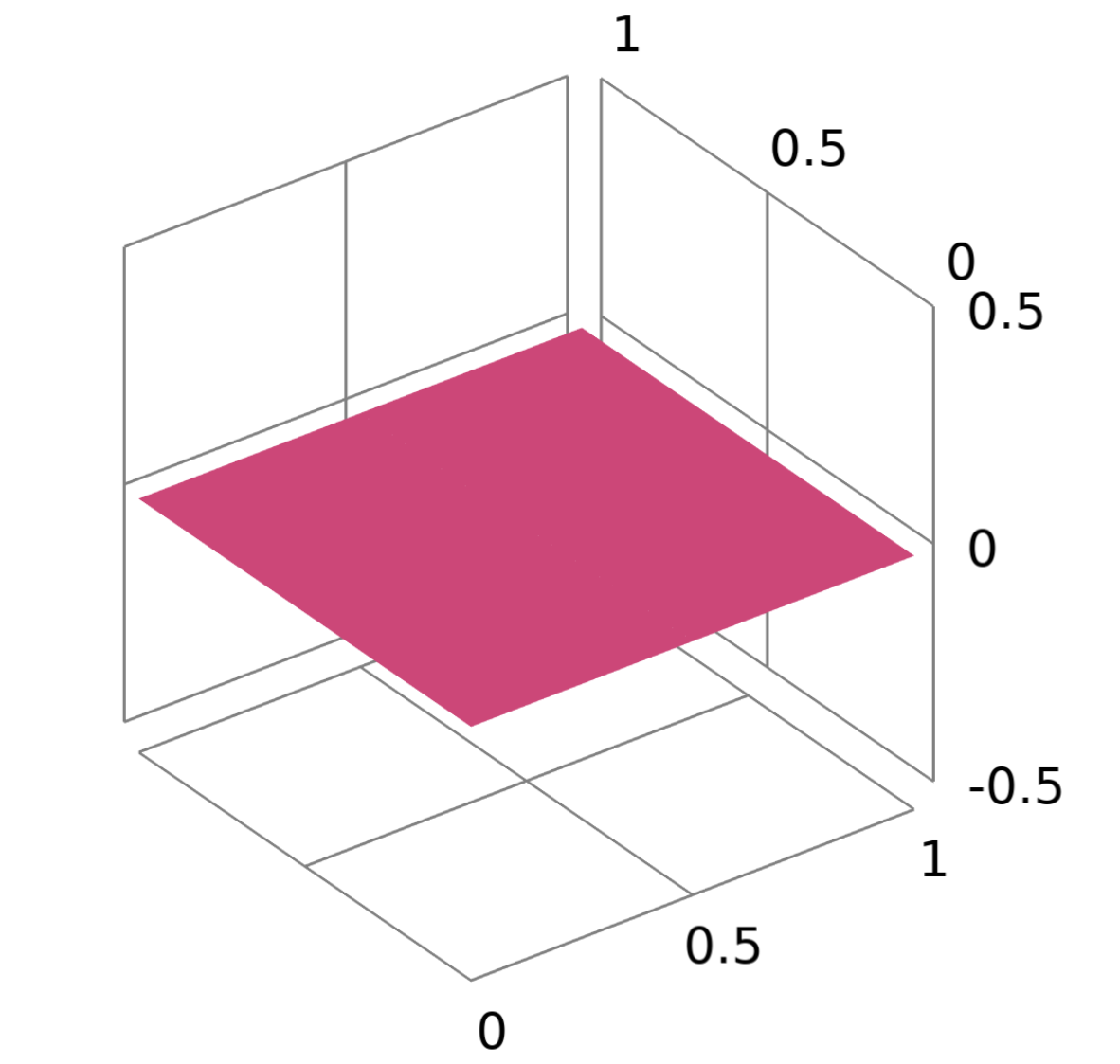}\includegraphics[width=5cm]{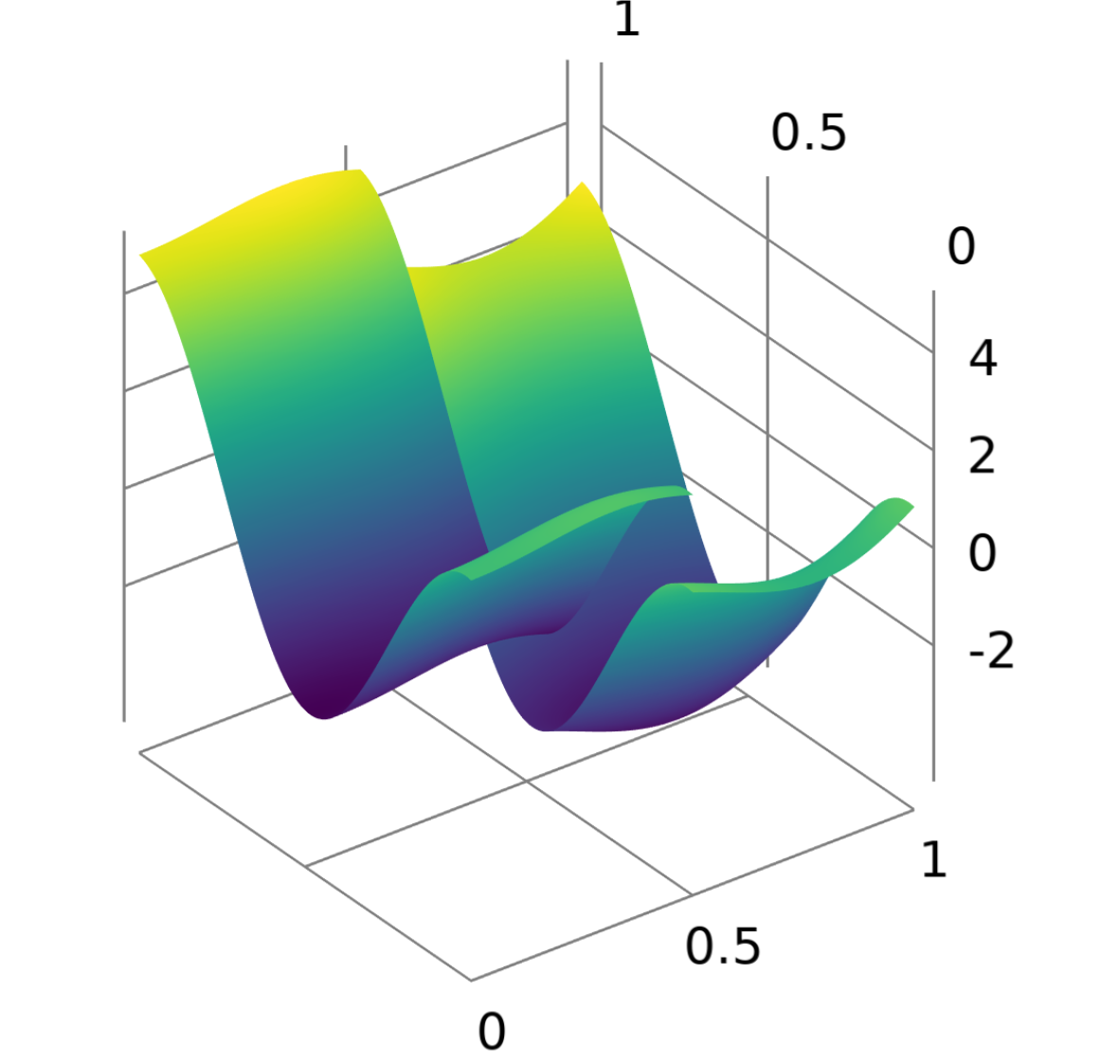}\caption{\label{fig:1}Desired control $w_{d}$ and desired state $v_{d}$
for problem \ref{prob:P3}.}
\end{figure}

Let ( for simplicity) $\Omega:=(0,1)^{2}$, and let the desired state
$v_{\text{d}}\in L^{2}(\Omega)$ given by 
\[
v_{d}(x,y):=\begin{cases}
x\sin(2\pi x)+3\cos(2\pi y)+2y & \text{if }x\leq\tfrac{1}{2},\\
x\sin(2\pi x)+3\cos(2\pi y)+2y-2 & \text{if }x>\tfrac{1}{2}
\end{cases}
\]
for $(x,y)\in\Omega$. As illustrated in Fig. \ref{fig:1}~. this
function features a discontinuity; hence, it belongs to $L^{2}(\Omega)$
rather than $H^{1}(\Omega)$. We set $w_{d}\equiv0$ and choose the
Tikhonov parameter $\lambda=10^{-4}$.

\begin{figure}[t]
\includegraphics[width=5cm]{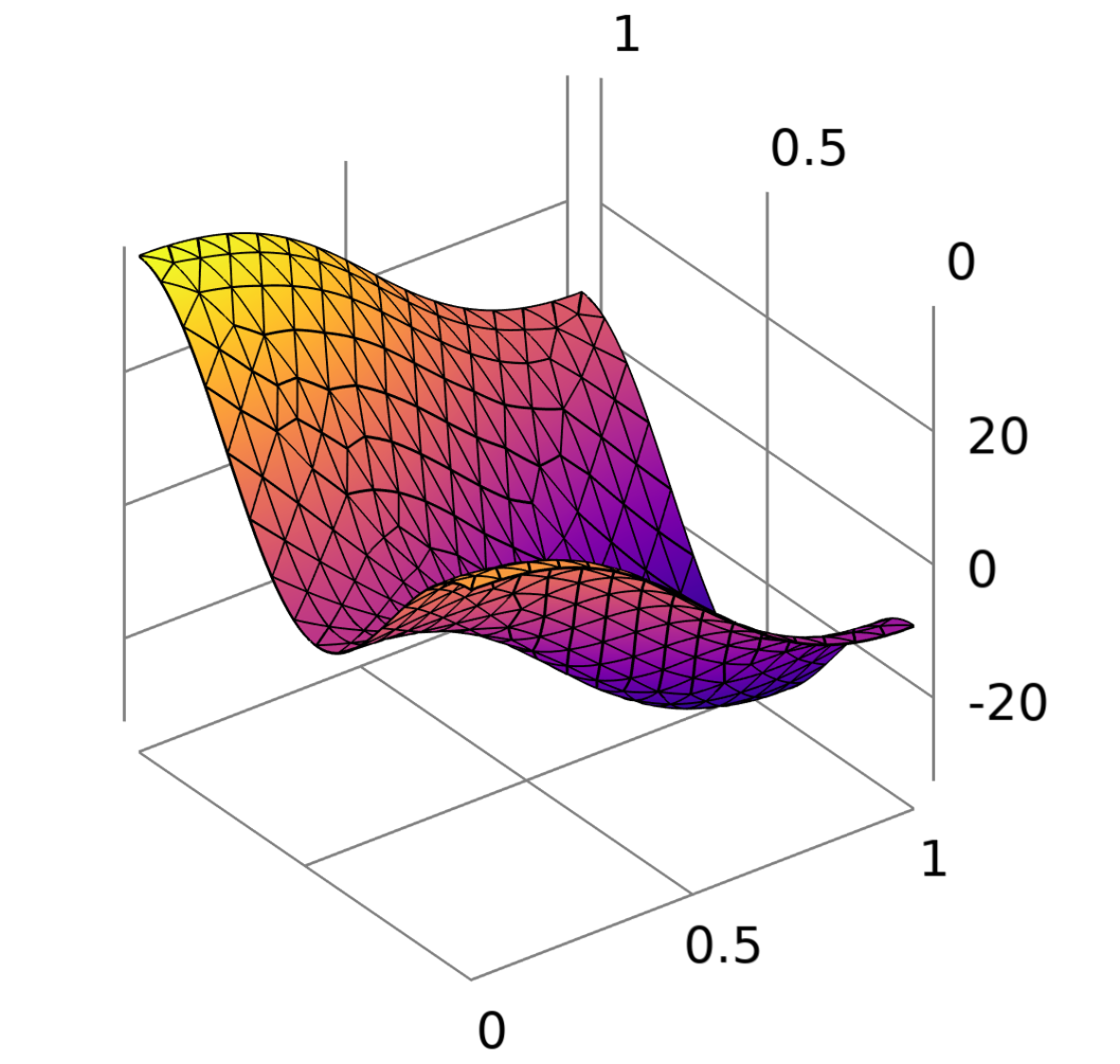}\includegraphics[width=5cm]{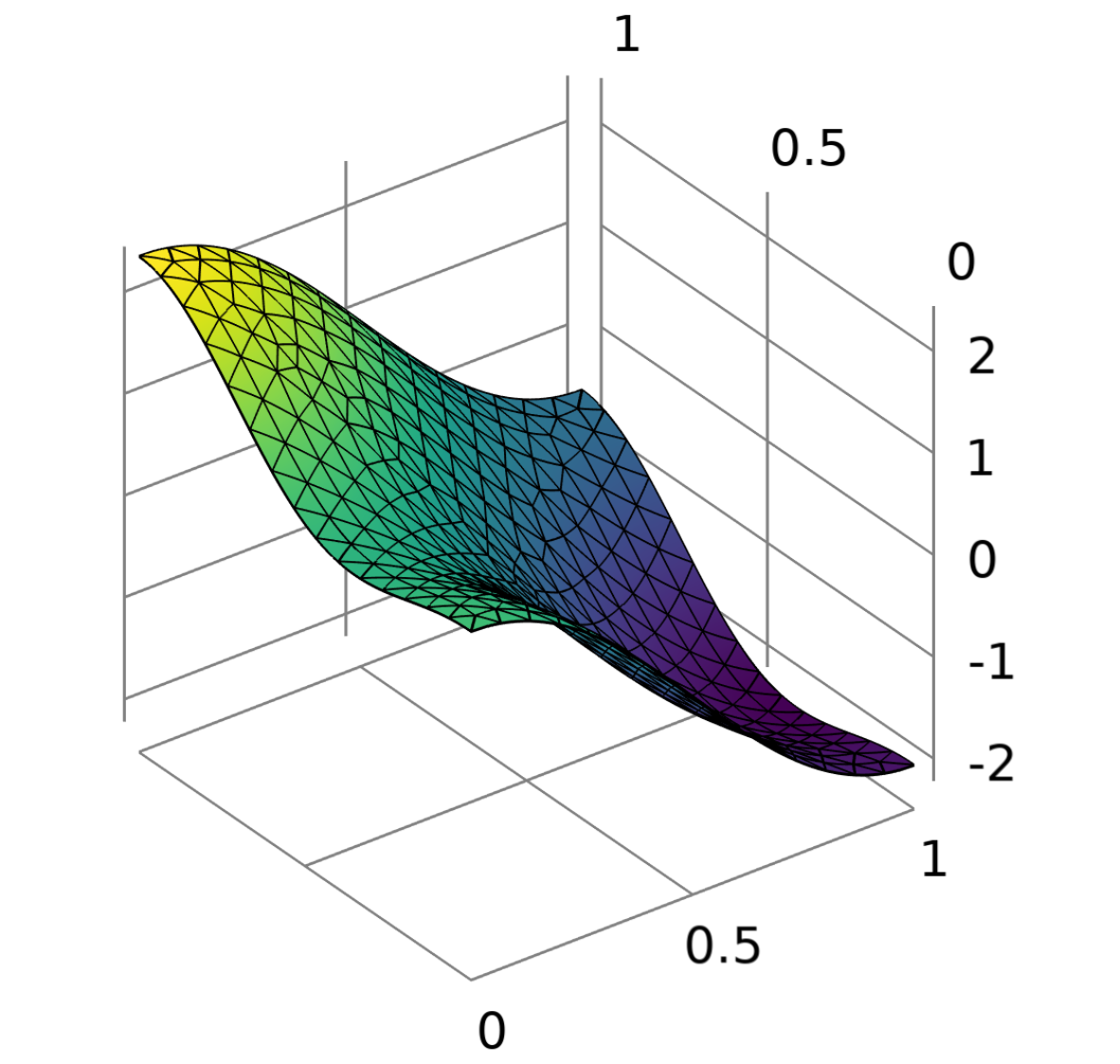}\includegraphics[width=5cm]{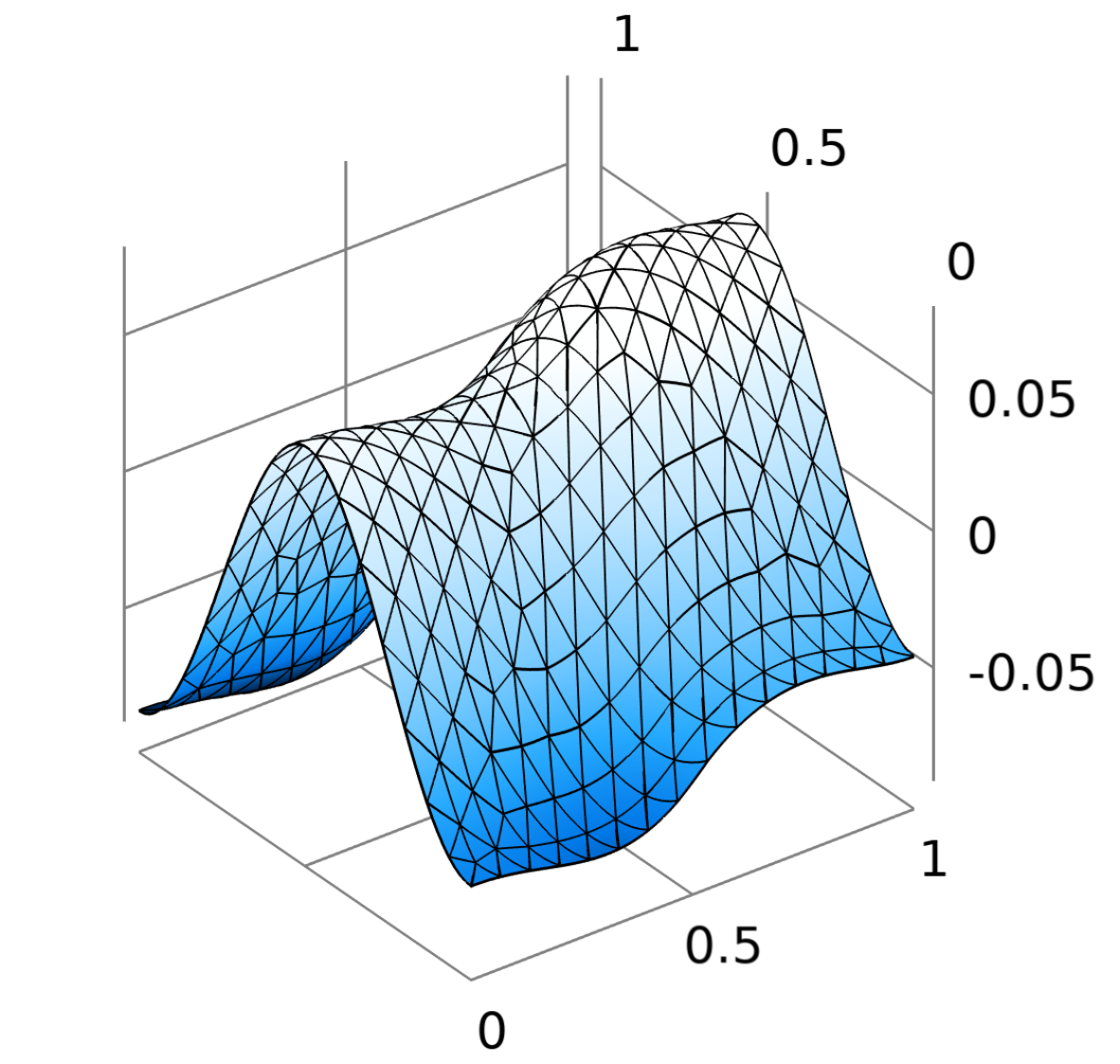}\caption{\label{fig:2}Computed optimal control, optimal state and adjoint
state for Problem \ref{prob:P3}, Variant A (left to right).}
\end{figure}

\begin{figure}[t]
\includegraphics[width=5cm]{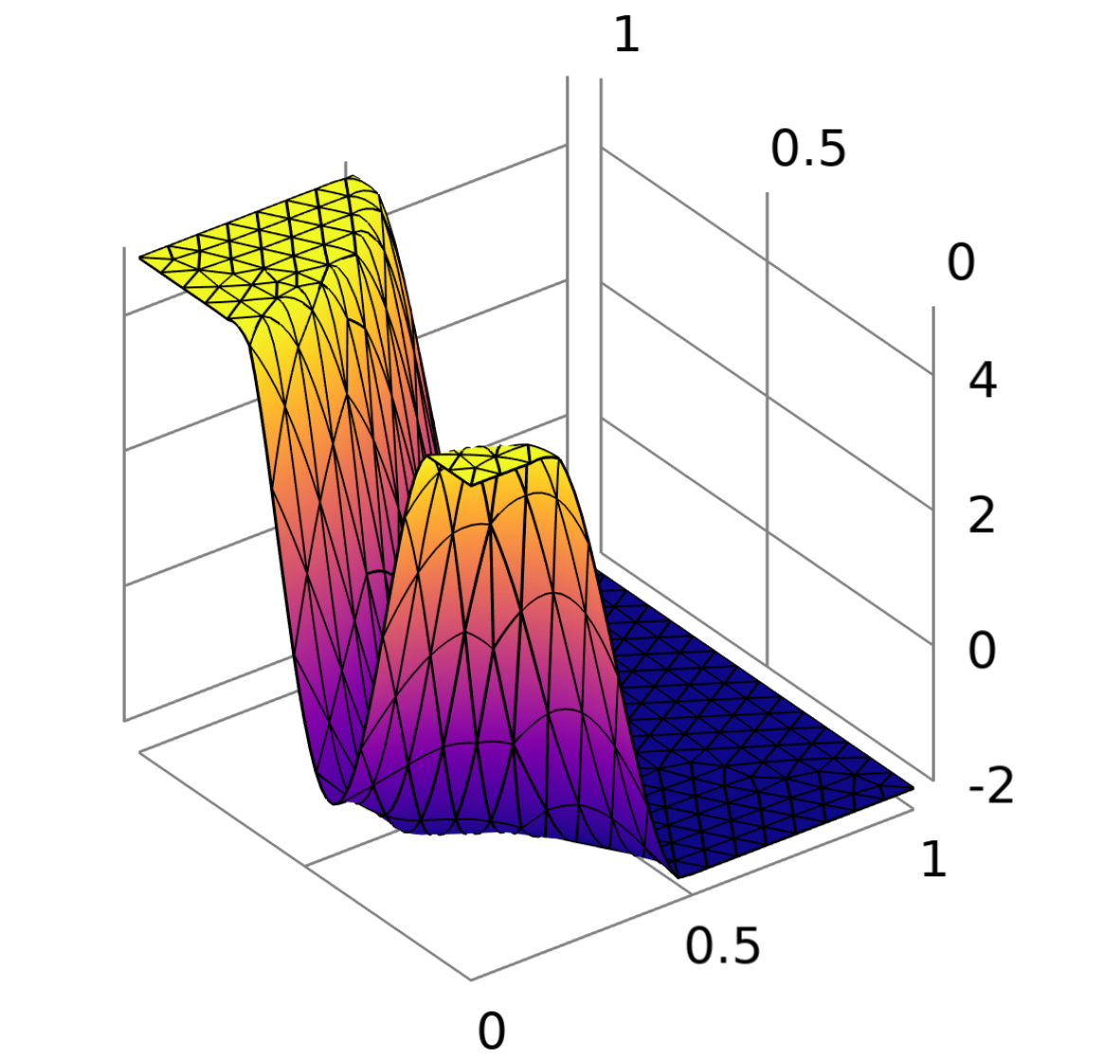}\includegraphics[width=5cm]{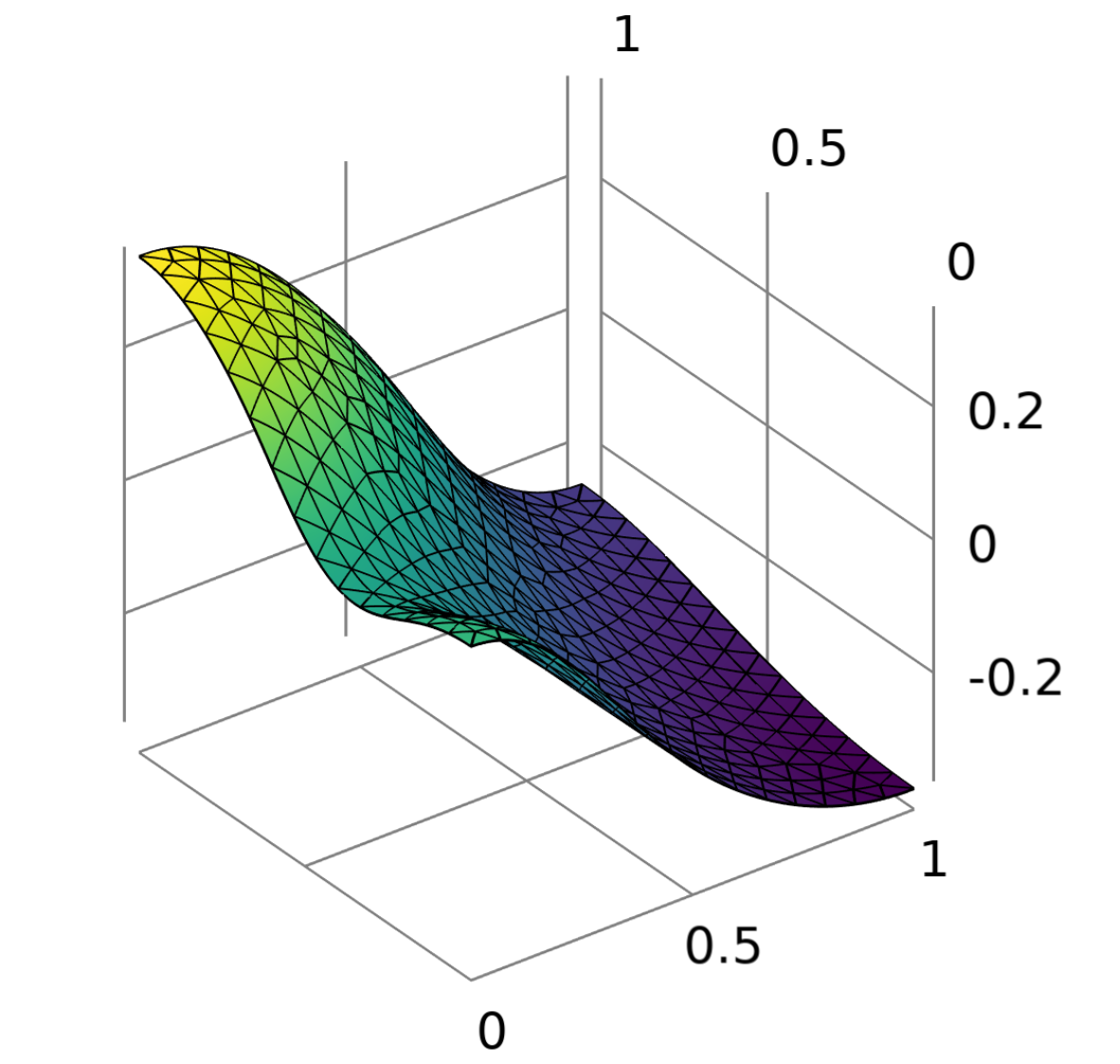}\includegraphics[width=5cm]{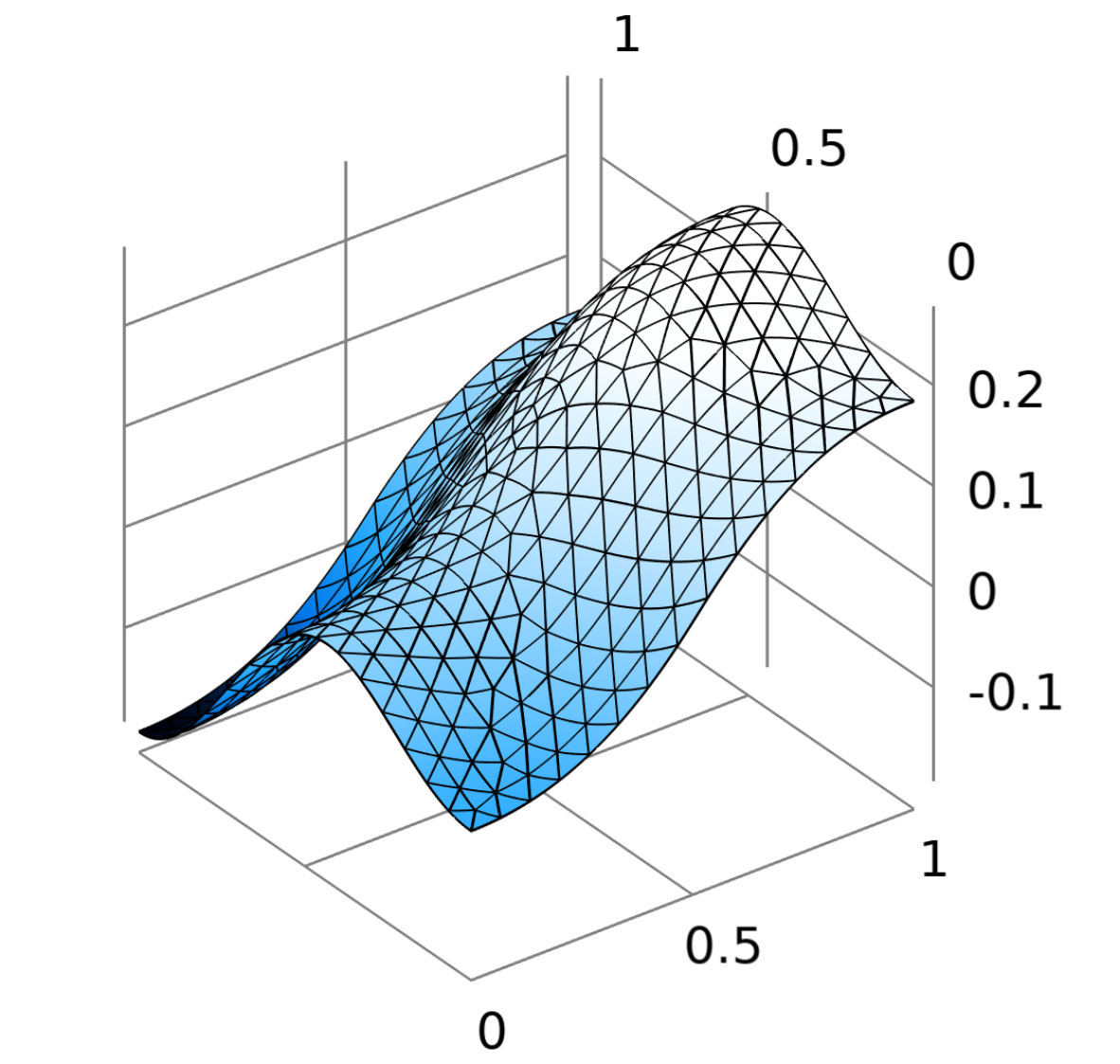}\caption{\label{fig:3}Computed optimal control, optimal state and adjoint
state for Problem \ref{prob:P3}, Variant B (left to right). Path-following
stops at $\gamma_{k}=10^{6}$.}
\end{figure}

\begin{figure}[t]
\includegraphics[width=5cm]{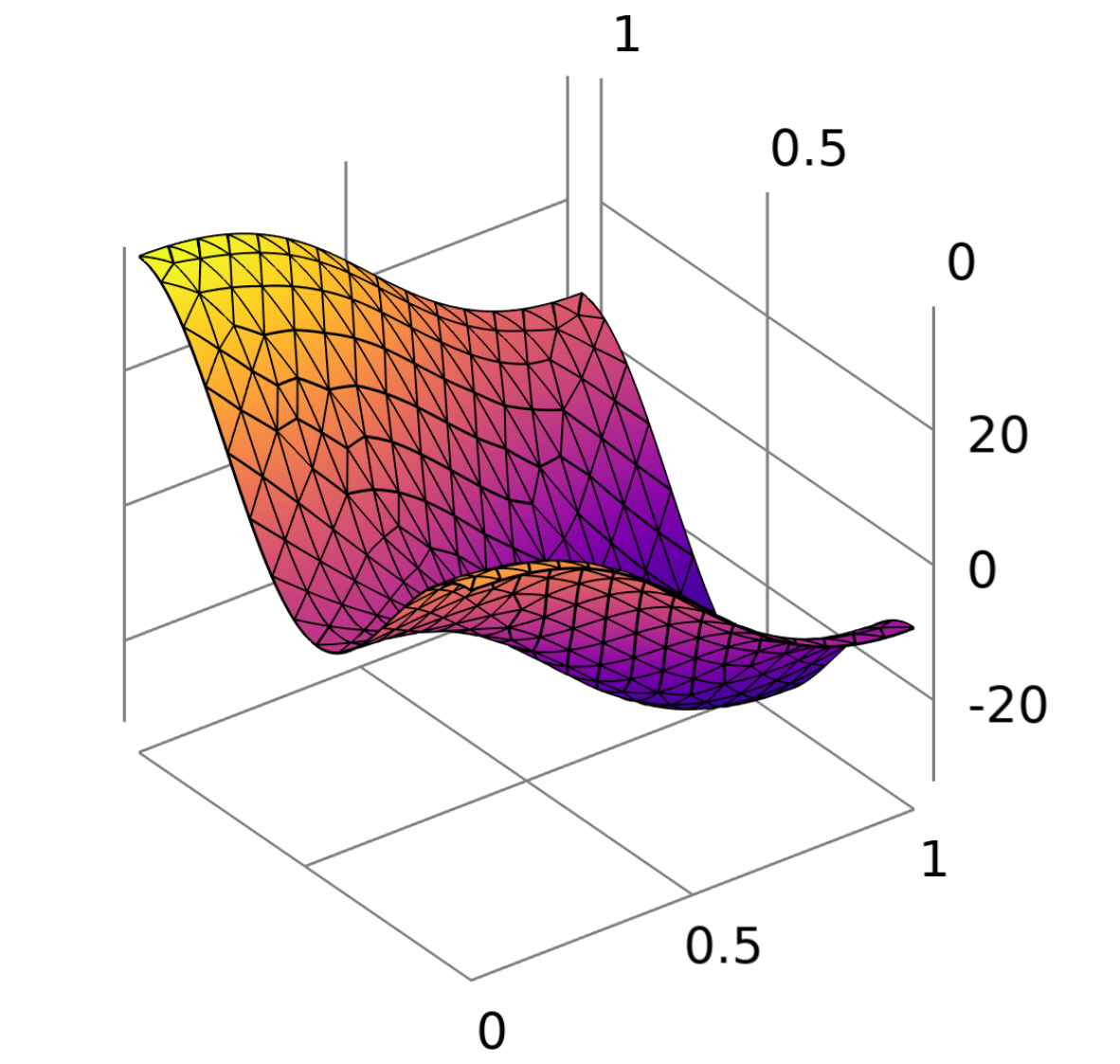}\includegraphics[width=5cm]{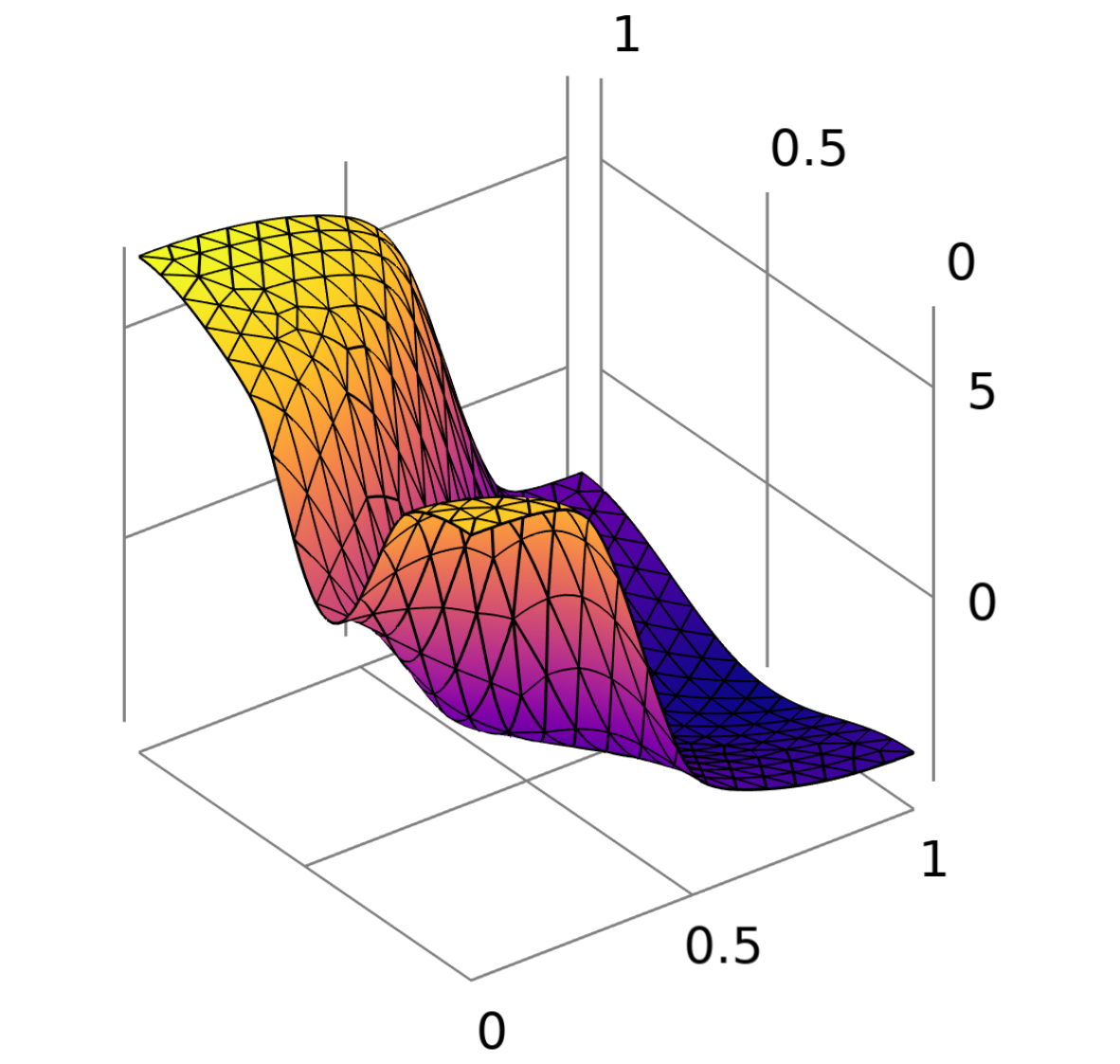}\includegraphics[width=5cm]{fig3a}\caption{\label{fig:4} Controls $\bar{w}_{\gamma_{k}}$ for Problem \ref{prob:P3},
Variant B (left to right) $\gamma_{k}=10^{0}$ , $\gamma_{k}=10^{3}$,
$\gamma_{k}=10^{6}$. For small penalty parameters, the solution nearly
coincides with Variant A.}
\end{figure}

\begin{figure}[t]
\includegraphics[width=5cm]{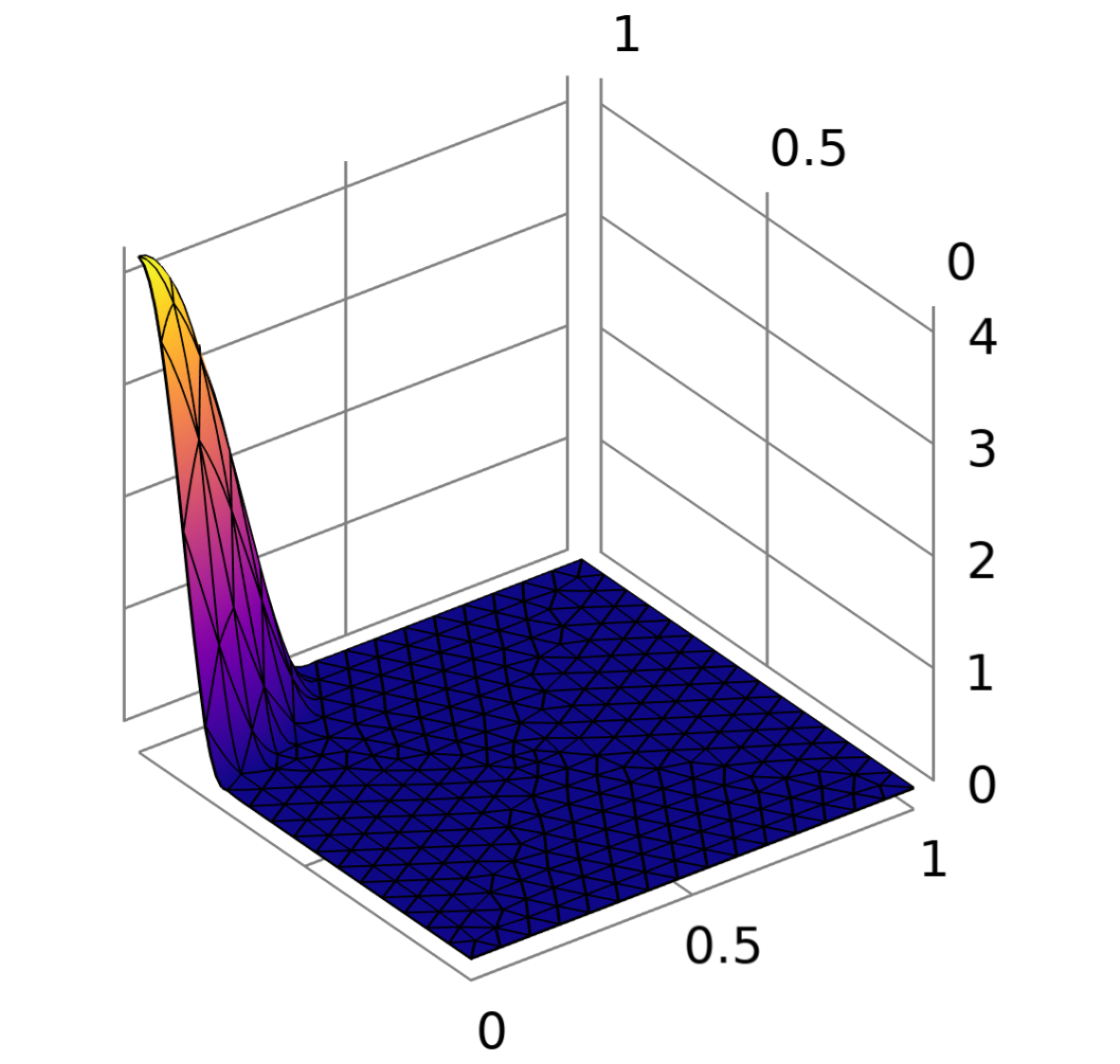}\includegraphics[width=5cm]{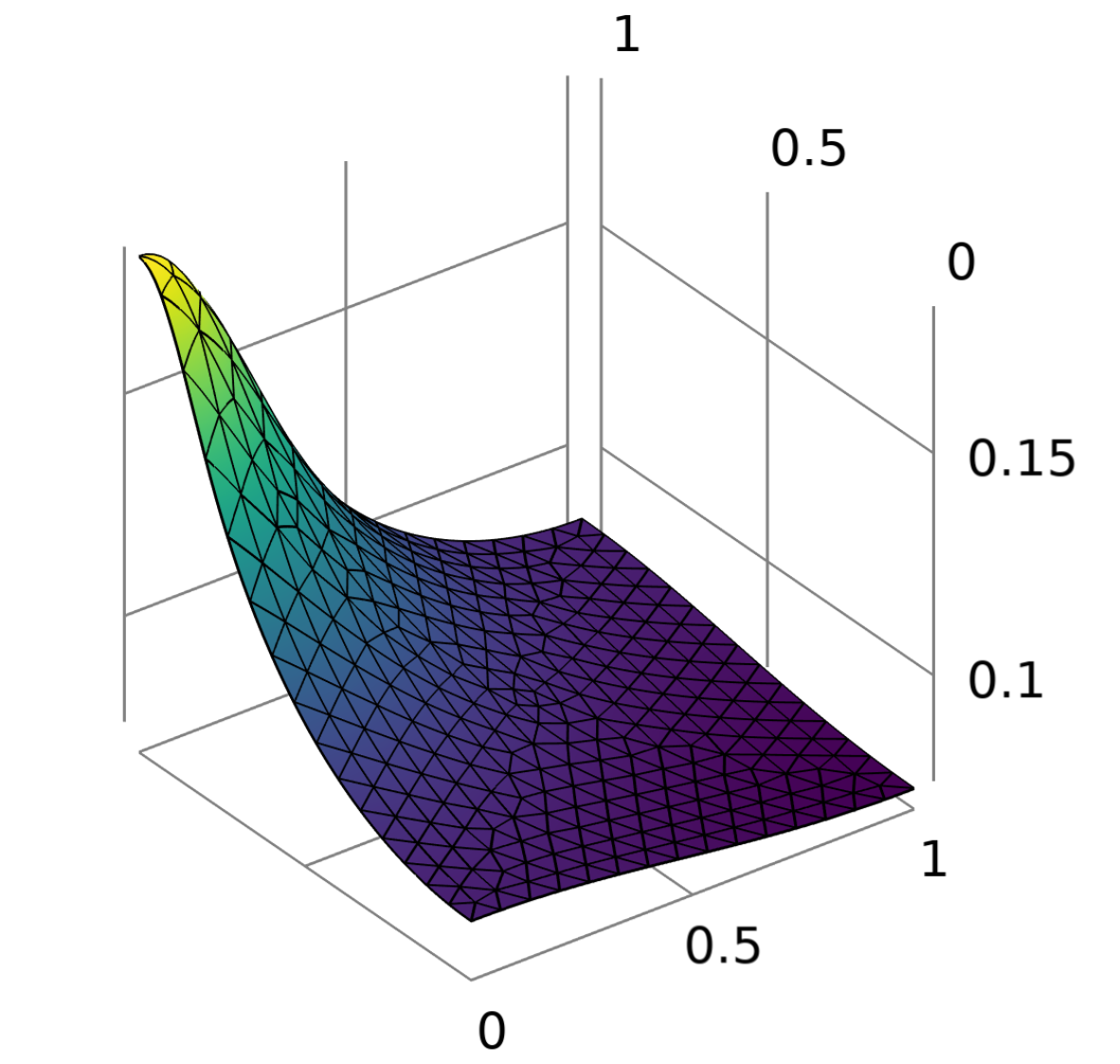}\includegraphics[width=5cm]{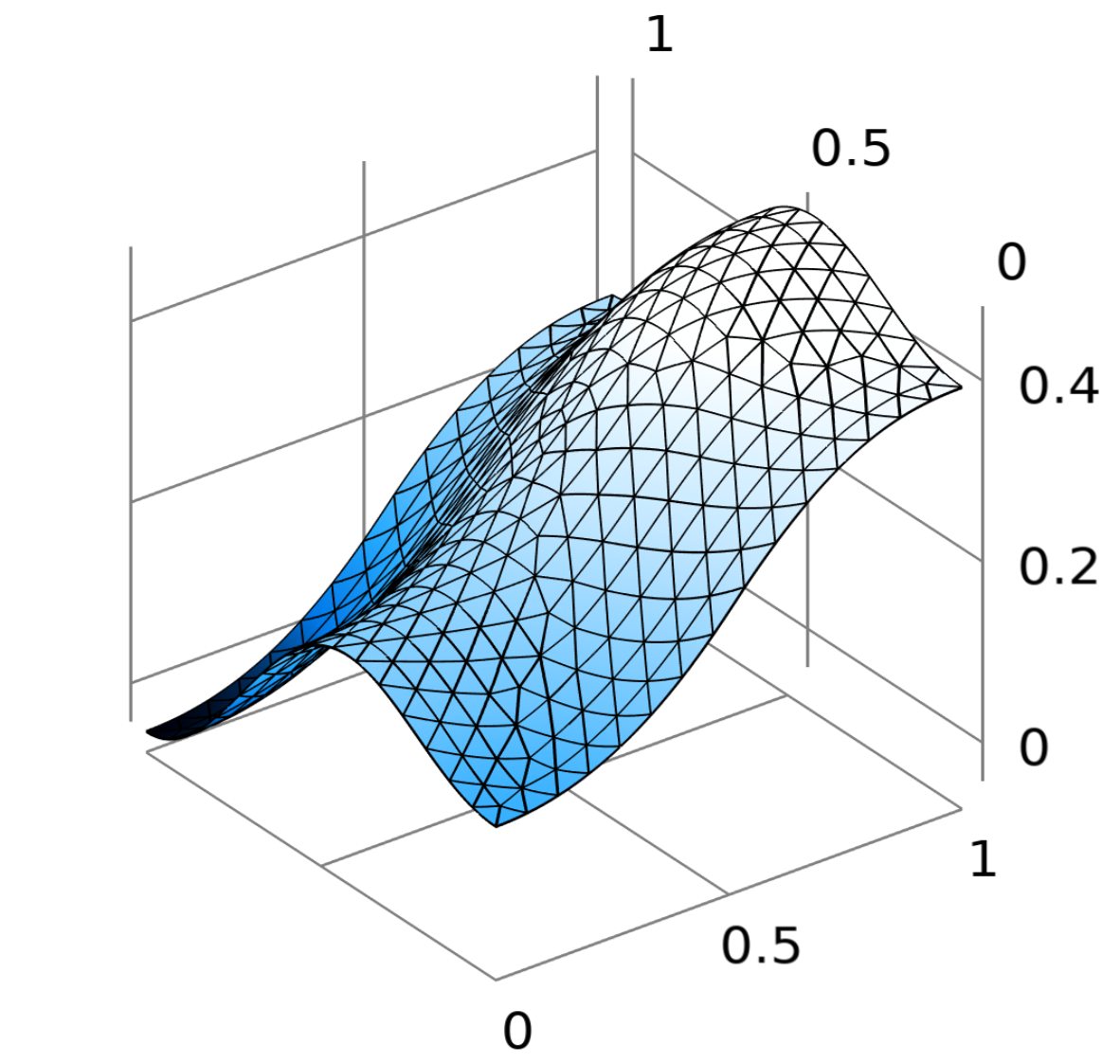}\caption{\label{fig:5} Computed optimal control, optimal state and adjoint
state for Problem \ref{prob:P3}, Variant C (left to right). Path-following
stops at $\gamma_{k}=10^{6}$-}
\end{figure}

\begin{figure}[t]
\includegraphics[width=5cm]{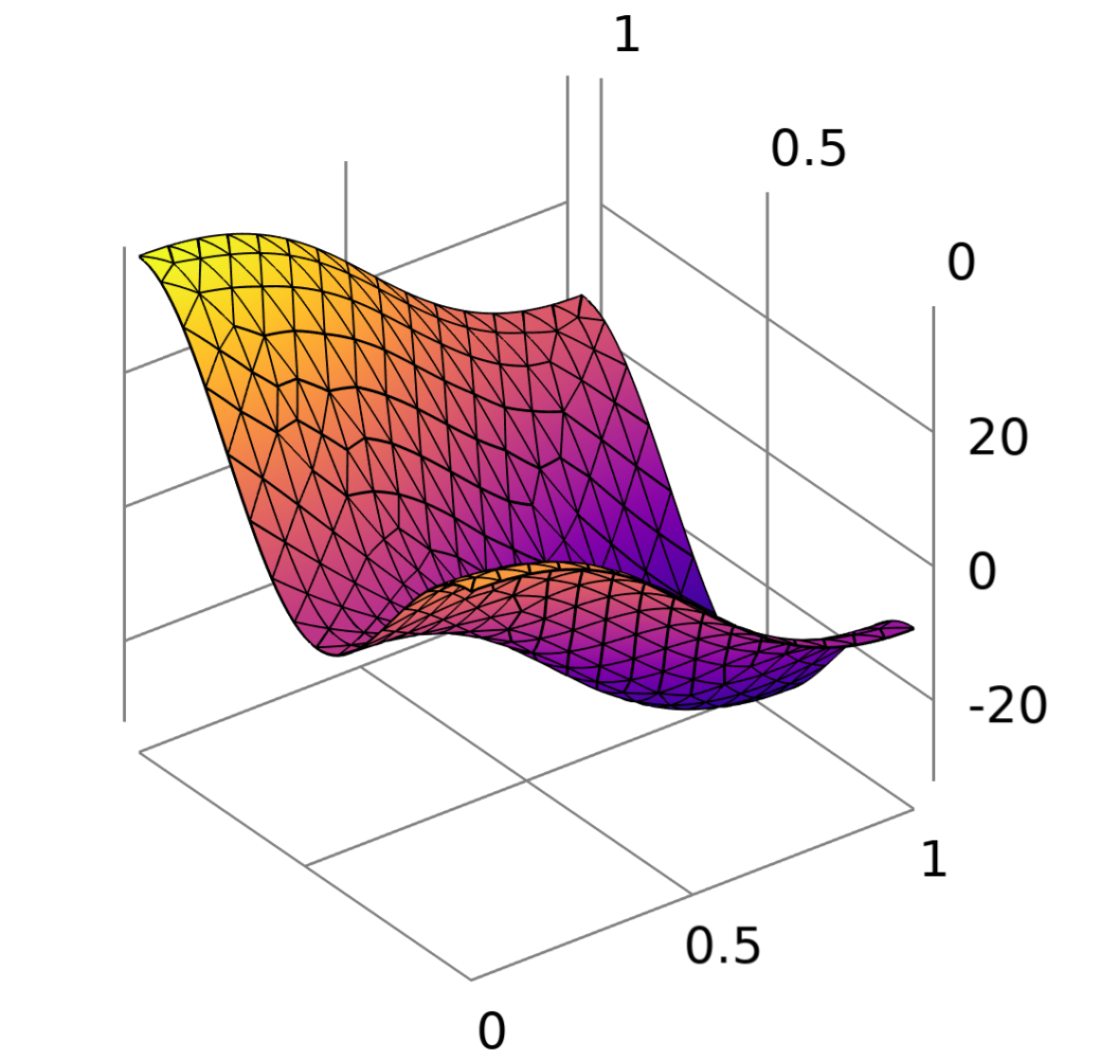}\includegraphics[width=5cm]{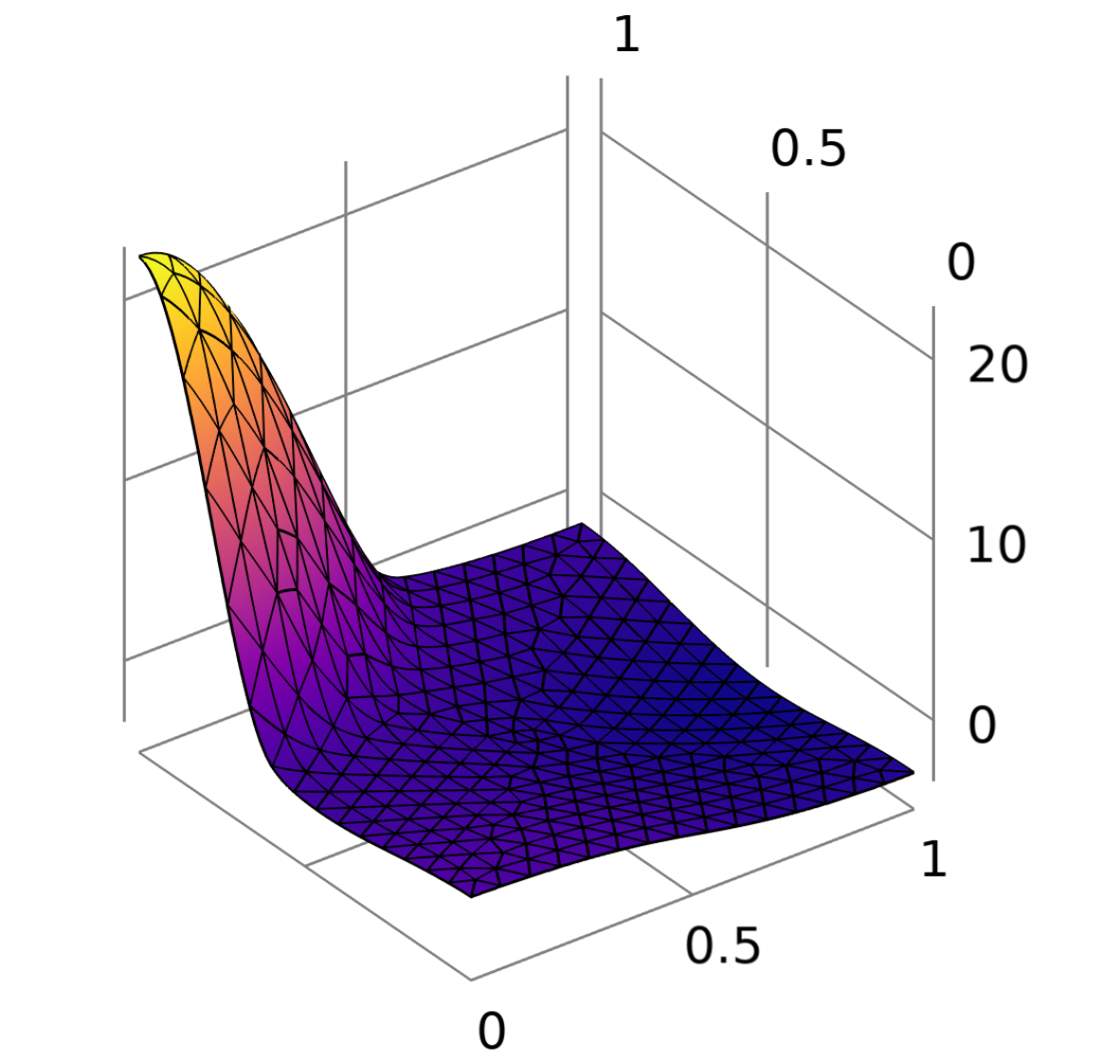}\includegraphics[width=5cm]{fig5a}\caption{\label{fig:6}Path-following behavior for $\bar{w}{}_{\gamma_{k}}$.
$\gamma_{k}=10^{0}$ , $\gamma_{k}=10^{3}$, $\gamma_{k}=10^{6}$
(left to right).}
\end{figure}

We consider three variants of the problem featuring different types
of control constraints.
\begin{description}
\item [{Variant~A}] No constraints are imposed on the control, i.e., $\underline{w}=-\infty$
and $\bar{w}=\infty$. Because the penalty terms vanish, the system
becomes linear, and the solution is obtained after a single Newton
step. The numerical solutions are presented in Fig. \ref{fig:2}.
\item [{Variant~B}] Lower and upper bounds are added with $\underline{w}=-2$
and $\bar{w}=5$. All other settings remain unchanged. Due to the
small Tikhonov parameter, the control profile is rather steep (Figure
\ref{fig:3}). As the penalty parameter grows, the control profile
becomes smoother ( Figure \ref{fig:4}).
\item [{Variant~C}] Only a lower bound is imposed with $\underline{w}=0$,
while $\bar{w}=\infty$, restricting the control to be non-negative.
The numerical results are presented in Figure \ref{fig:5}, and the
influence of the path-following is illustrated in Figure \ref{fig:6}.
\end{description}
For further theoretical background on the numerical treatment of this
problem, we refer to \citep{Deng2019}.

\subsection{Controls from $H^{1}(\Omega)$ and Gradient Constraints for the Control\label{prob:P4}}

\paragraph{Problem setting and optimality system}

As a second optimal control problem, we consider
\[
\min_{v\in L^{2}(\Omega),w=\in H^{1}(\Omega)}j(v,w)
\]
with 
\[
j(v,w):=\frac{1}{2}\|v-v_{d}\|^{2}_{L^{2}(\Omega)}+\frac{\lambda}{2}\|w-w_{d}\|^{2}_{H^{1}(\Omega)}\,,
\]
subject to
\begin{equation}
\left.\begin{aligned}-\nabla\cdot\nabla v+v & =w &  & \text{in }\Omega,\\
\mathbf{n}\cdot\nabla v & =0 &  & \text{on }\Gamma,
\end{aligned}
\right\} \label{eq:P4}
\end{equation}
 and the directional gradient constraint:
\[
\boldsymbol{b}(x)\cdot\nabla w(x)=0\text{ almost everywhere in }\Omega.
\]
To enforce the gradient constraint on the control, we must ensure
that $w\in H^{1}(\Omega)$, which is guaranteed by including the$H^{1}$-regularization
term in the objective functional.

Note that the gradient constraints is a special case of a broader
framework analyzed in \citep{Deng2019a}. A primary practical application
of this setting is forcing the control to remain constant along a
specific direction or across a subdomain $\Omega_{C}\subset\Omega$
(see, e.g., \citep{Clason2020}).

To overcome the numerical difficulties associated with exact gradient
constraints, \citep{Deng2019a}, proposed replacing the gradient constrained
problem with an auxiliary penalized surrogate problem. For a given
sequence of penalty parameters $\gamma_{k}\in\mathbb{R}_{+}$, we
minimize: 
\[
j_{\gamma_{k}}(v,w):=\frac{1}{2}\|v-v_{d}\|^{2}_{L^{2}}+\frac{\lambda}{2}\|w-w_{d}\|^{2}_{H^{1}(\Omega)}+\frac{\gamma_{k}}{2}\|\boldsymbol{b}\cdot\nabla w\|^{2}_{L^{2}(\Omega)}
\]
subject to the PDE constraint (\ref{eq:P4})As shown in \citep{Deng2019a},
as $\gamma_{k}\to\infty$ for $k\to\infty$, the solution to the surrogate
problem converges to the solution of the original constrained problem.

The optimality system in weak form is given by:
\begin{align*}
\int_{\Omega}\nabla ph+ph\,dx-\int_{\Omega}vh\,dx & =-\int_{\Omega}v_{d}h\,dx\,,\\
\int_{\Omega}ph\,dx+\int_{\Omega}\left(\lambda\mathbb{I}_{d}+\gamma_{k}b^{\top}b\right)\nabla w\nabla h+\lambda w_{\gamma_{k}}h\,dx & =\lambda\int_{\Omega}\nabla w_{d}\nabla h+w_{d}h\,dx\,,\\
\int_{\Omega}\nabla v\nabla h+vh\,dx & =\int_{\Omega}w_{\gamma_{k}}h\,dx\,,
\end{align*}
for all test functions $h\in H^{1}(\Omega)$, where $\mathbf{I}$
denotes the identity matrix.

Dividing the second equation by $\lambda$, this weak system can be
interpreted as a system of three coupled elliptic PDEs:
\begin{equation}
\left.\begin{aligned}-\nabla\cdot\nabla p+p & =v-v_{d} &  & \text{in }\Omega,\\
\mathbf{n}\cdot\nabla p & =0 &  & \text{on }\Gamma,\\
-\nabla\cdot\left(\left(\mathbf{I}+\frac{\gamma_{k}}{\lambda}\mathbf{b}^{\top}\mathbf{b}\right)\nabla w_{\gamma_{k}}\right)+w_{\gamma_{k}} & =-\frac{1}{\lambda}p-\nabla\cdot\nabla w_{d}+w_{d} &  & \text{in }\Omega,\\
\mathbf{n}\cdot\nabla w_{\gamma_{k}} & =0 &  & \text{on }\Gamma,\\
-\nabla\cdot\nabla v+v & =w_{\gamma_{k}} &  & \text{in }\Omega,\\
\mathbf{n}\cdot\nabla v & =0 &  & \text{on }\Gamma.
\end{aligned}
\right\} \label{eq:systemP1}
\end{equation}
Notice that the diffusion coefficient tensor $\mathbf{c}=\mathbf{I}+\frac{\gamma_{k}}{\lambda}\mathbf{b}^{\top}\mathbf{b}$
in the second PDE is no longer a simple scalar, but a full matrix-valued
tensor.

\paragraph{Numerical Examples}

\begin{figure}[t]
\includegraphics[width=5cm]{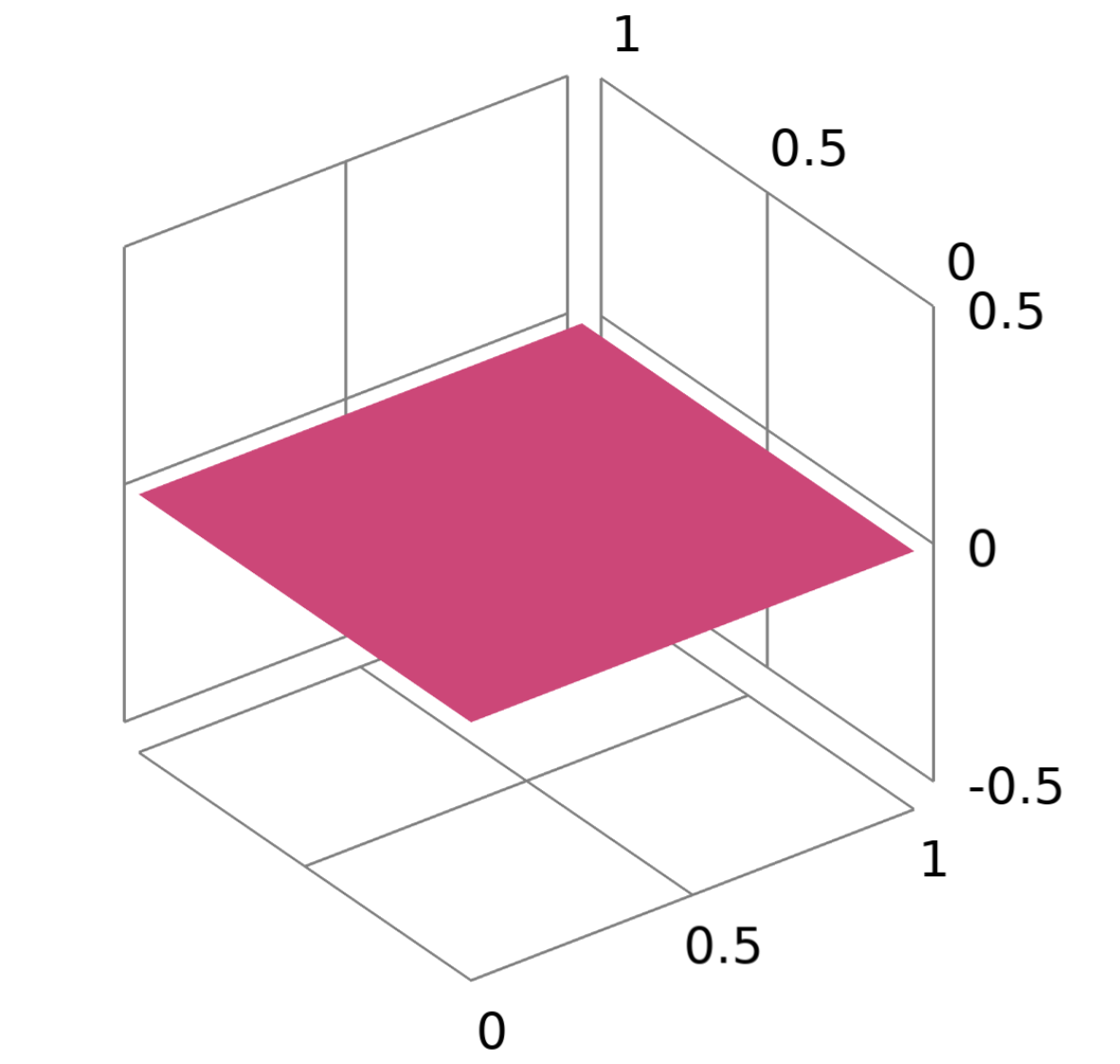}\includegraphics[width=5cm]{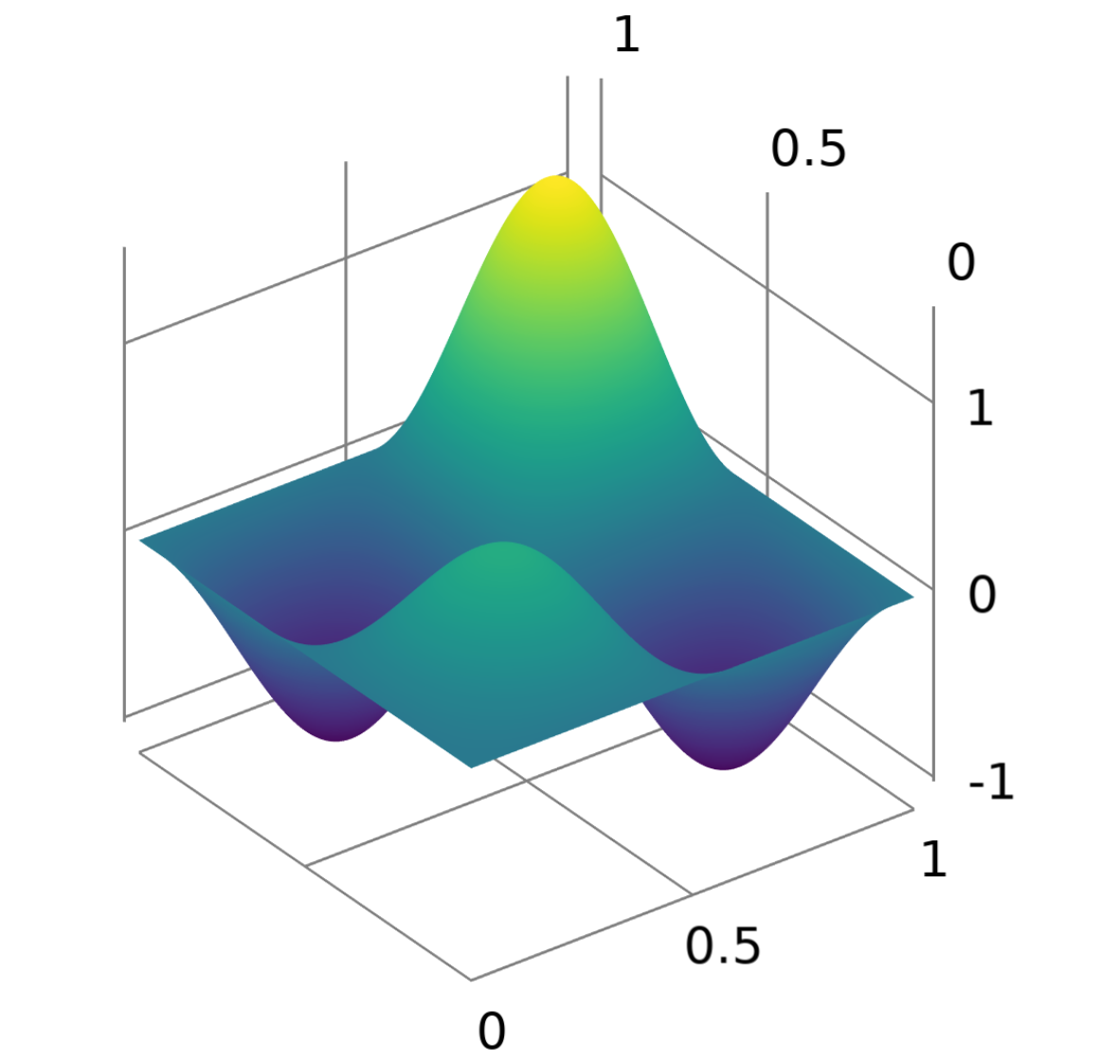}

\caption{\label{fig:7}Desired control $w_{d}$ (left) and desired state $v_{d}$
(right) .}
\end{figure}

We consider two benchmark variants. For both cases, we choose $\lambda=10^{-3}$
and $w_{d}\equiv0$. The domain is $\Omega=(0,1)^{2}$, with a subdomain
$\Omega_{C}=(0.6,0.9)^{2}\subset\Omega$. The desired state $v_{d}$
is set to $v_{d}(x,y)=(x+y)\sin(2\pi x)\sin(2\pi y)$, shown in Figure
\ref{fig:7}.

\paragraph{Variant A}

In the first experiment, we impose two linearly independent constraints
in $\Omega_{C}$:
\[
\mathbf{b}_{1}(x)\cdot\nabla w=0\quad\text{and}\quad\mathbf{b}_{2}(x)\cdot\nabla w=0\quad\text{a.e. in }\Omega_{C},
\]
with $\mathbf{b}_{1}=[1,0]$ and $\mathbf{b}_{2}=[0,1]$.
Constraining the gradient along two linearly independent directions
forces the control $w$ to be completely constant across the subdomain
$\Omega_{C}$.

The corresponding penalized objective functional incorporates both
penalty terms:

\[
j_{\gamma_{k}}(v,w):=\frac{1}{2}\|v-v_{d}\|^{2}_{L^{2}}+\frac{\lambda}{2}\|w\|^{2}_{H^{1}(\Omega)}+\frac{\gamma_{k}}{2}\|\boldsymbol{b}_{1}\cdot\nabla w\|_{L^{2}(\Omega)}+\frac{\gamma_{k}}{2}\|\boldsymbol{b}_{2}\cdot\nabla w\|_{L^{2}(\Omega)}
\]
The resulting strong form of the optimality system is given by:
\begin{equation}
\left.\begin{aligned}-\nabla\cdot\nabla p+p & =v-v_{d} &  & \text{in }\Omega,\\
\mathbf{n}\cdot\nabla p & =0 &  & \text{on }\Gamma,\\
-\nabla\cdot\left(\left(\mathbf{I}+\frac{\gamma_{k}}{\lambda}\chi_{\Omega_{C}}(x,y)(\mathbf{b}^{\top}_{1}\mathbf{b}_{1}+\mathbf{b}^{\top}_{2}\mathbf{b}_{2})\right)\nabla w_{\gamma_{k}}\right)+w_{\gamma_{k}} & =-\frac{1}{\lambda}p &  & \text{in }\Omega,\\
\mathbf{n}\cdot\nabla w_{\gamma_{k}} & =0 &  & \text{on }\Gamma,\\
-\nabla\cdot\nabla v+v & =w_{\gamma_{k}} &  & \text{in }\Omega,\\
\mathbf{n}\cdot\nabla v & =0 &  & \text{on }\Gamma,
\end{aligned}
\right\} \label{eq:SystemP2}
\end{equation}
where $\chi_{\Omega_{C}}(x,y)$ is the indicator function of the subdomain
$\Omega_{C}$.

~\\
For details we refer to \citep{Deng2019a}.

\paragraph{Implementation in COMSOL}

\begin{figure}[t]
\includegraphics[width=5cm]{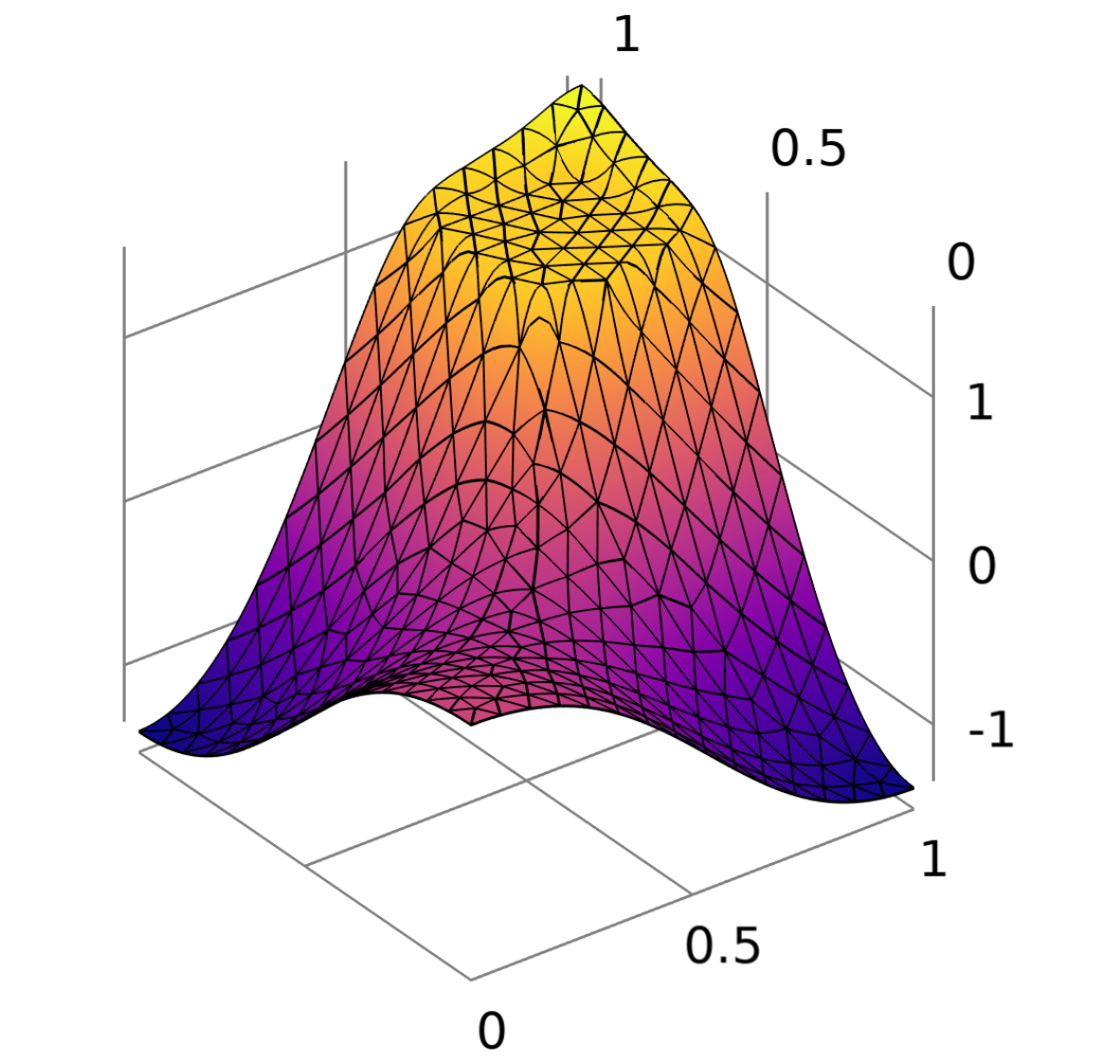}\includegraphics[width=5cm]{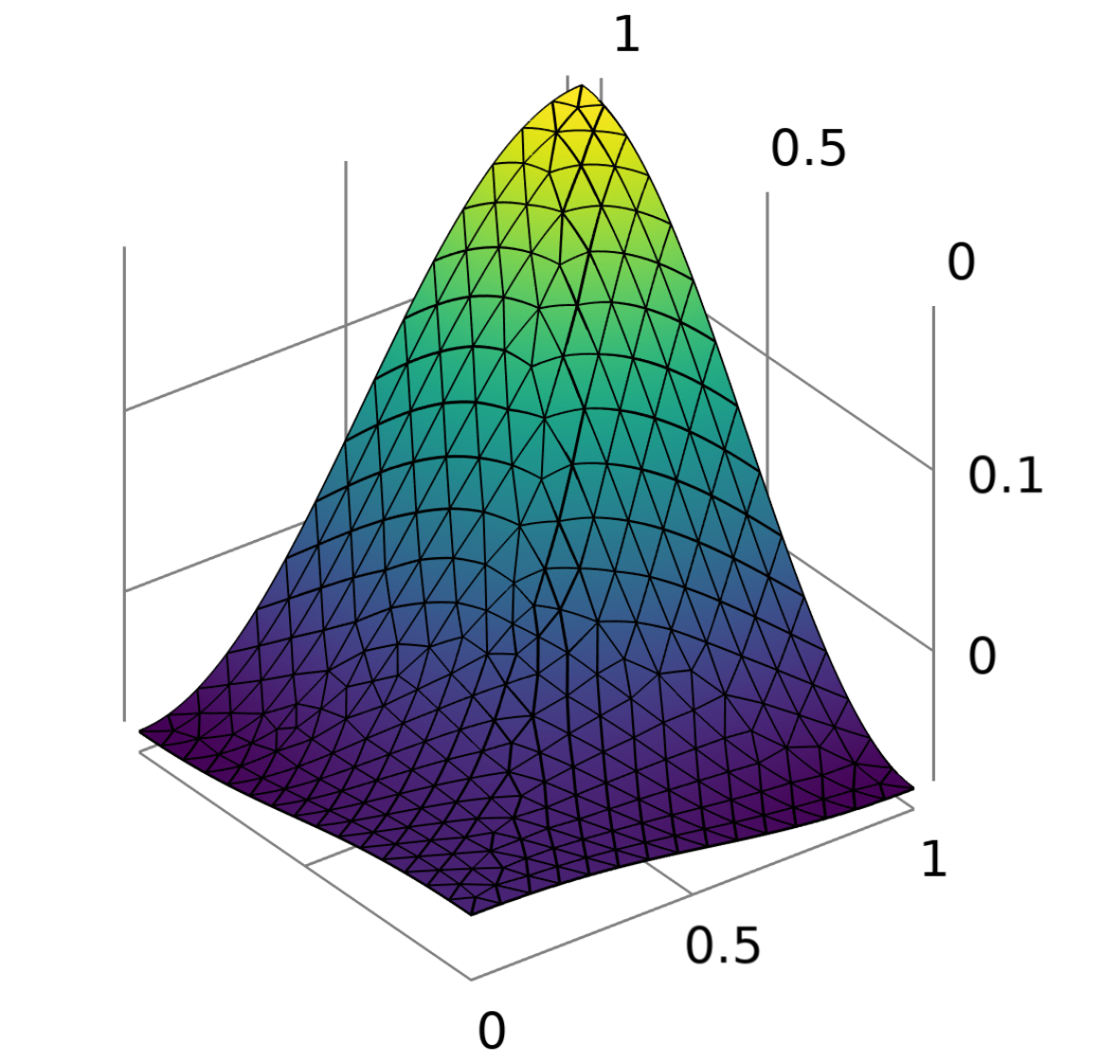}\includegraphics[width=5cm]{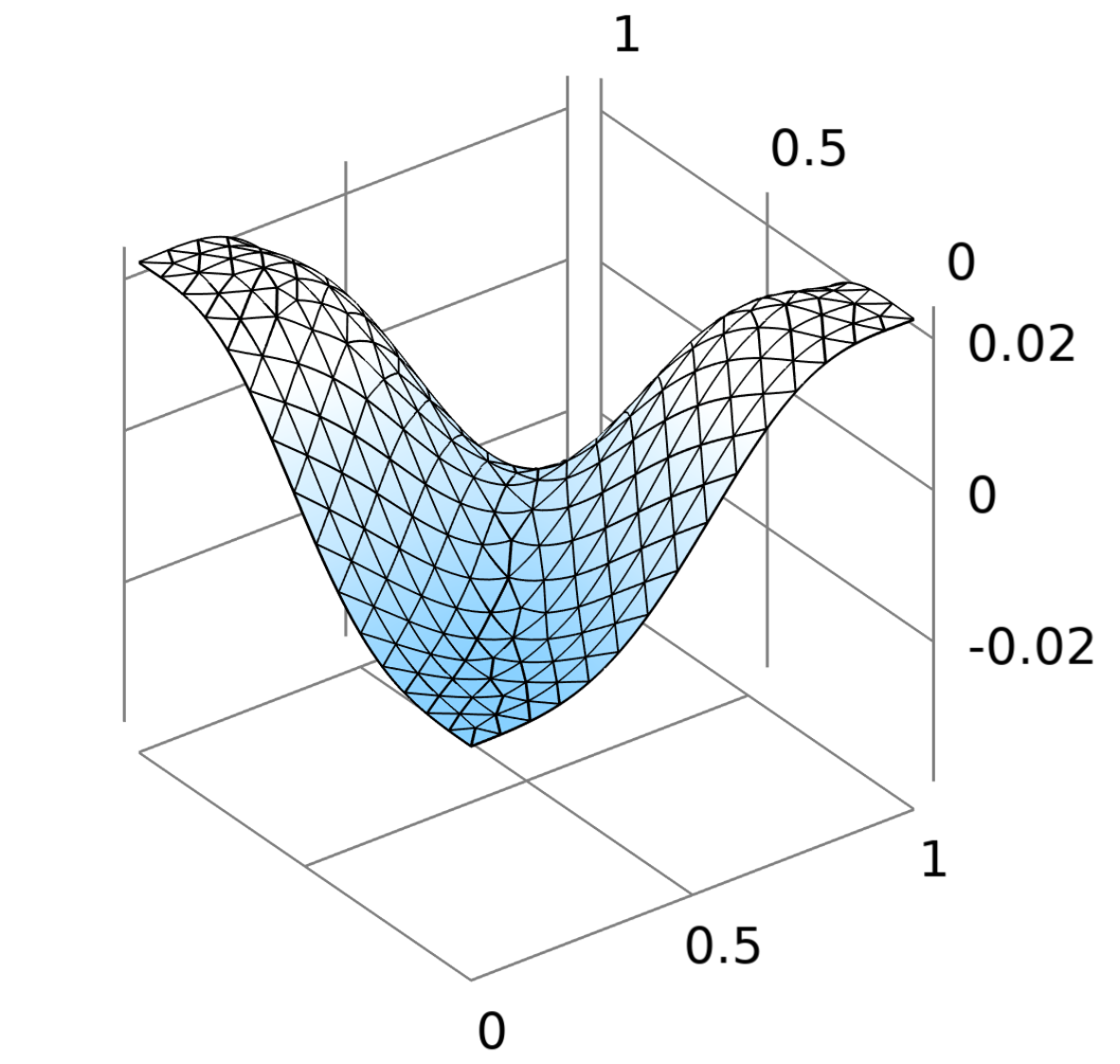}\caption{\label{fig:8}Optimal control, optimal state and adjoint state for
Variant A (left to right).}
\end{figure}

From Equation (\ref{eq:SystemP2}), we extract the diffusion coefficient
matrix $\mathbf{c}$ for the control equation: 
\[
c=\left(\mathbf{I}+\frac{\gamma_{k}}{\lambda}\chi_{\Omega_{C}}(x,y)(\mathbf{b}^{\top}_{1}\mathbf{b}_{1}+\mathbf{b}^{\top}_{2}\mathbf{b}_{2})\right).
\]
 For this specific setting with $\mathbf{b}_{1}=[1,0]^{\top}$ and
$\mathbf{b}_{2}=[0,1]^{\top}$, the matrix evaluates to:
\begin{align*}
c & =\left[\begin{array}{cc}
1 & 0\\
0 & 1
\end{array}\right]+\frac{\gamma_{k}}{\lambda}\chi_{\Omega_{C}}(x,y)\left(\left[\begin{array}{c}
1\\
0
\end{array}\right]\left[\begin{array}{cc}
1 & 0\end{array}\right]+\left[\begin{array}{c}
0\\
1
\end{array}\right]\left[\begin{array}{cc}
0 & 1\end{array}\right]\right)\\
 & =\left(1+\frac{\gamma_{k}}{\lambda}\chi_{\Omega_{C}}(x,y)\right)\left[\begin{array}{cc}
1 & 0\\
0 & 1
\end{array}\right]\,.
\end{align*}
Since this matrix remains isotropic, it is sufficient to set a scalar
coefficient function $c(x,y)=1+\frac{\gamma_{k}}{\lambda}\chi_{\Omega_{C}}(x,y)$.
Using COMSOL’s Parametric Sweep node with penalty steps $\gamma_{k}\in\{0,1,5,10\}$,
we obtain the numerical solutions shown in Figure \ref{fig:8}. As
expected, the control exhibits a flat, constant plateau on $\Omega_{C}$.

\paragraph{Variant B}

In the second experiment, we impose only a single directional constraint:
$\mathbf{b}=[1,1]$ on $\Omega_{C}$. Here, the control $w$
is not forced to be constant overall in $\Omega_{C}$, but only constant
along the diagonal direction $\mathbf{b}$ within $\Omega_{C}$.

The strong form of the optimality system differs only in the diffusion
tensor for $w_{\gamma_{k}}$:
\[
\mathbf{c}=\begin{bmatrix}1 & 0\\
0 & 1
\end{bmatrix}+\frac{\gamma_{k}}{\lambda}\chi_{\Omega_{C}}(x,y)\left(\begin{bmatrix}1\\
1
\end{bmatrix}\begin{bmatrix}1 & 1\end{bmatrix}\right)=\begin{bmatrix}1 & 0\\
0 & 1
\end{bmatrix}+\frac{\gamma_{k}}{\lambda}\chi_{\Omega_{C}}(x,y)\begin{bmatrix}1 & 1\\
1 & 1
\end{bmatrix}.
\]

\paragraph{Implementation in COMSOL}

\begin{figure}[t]
\includegraphics[width=5cm]{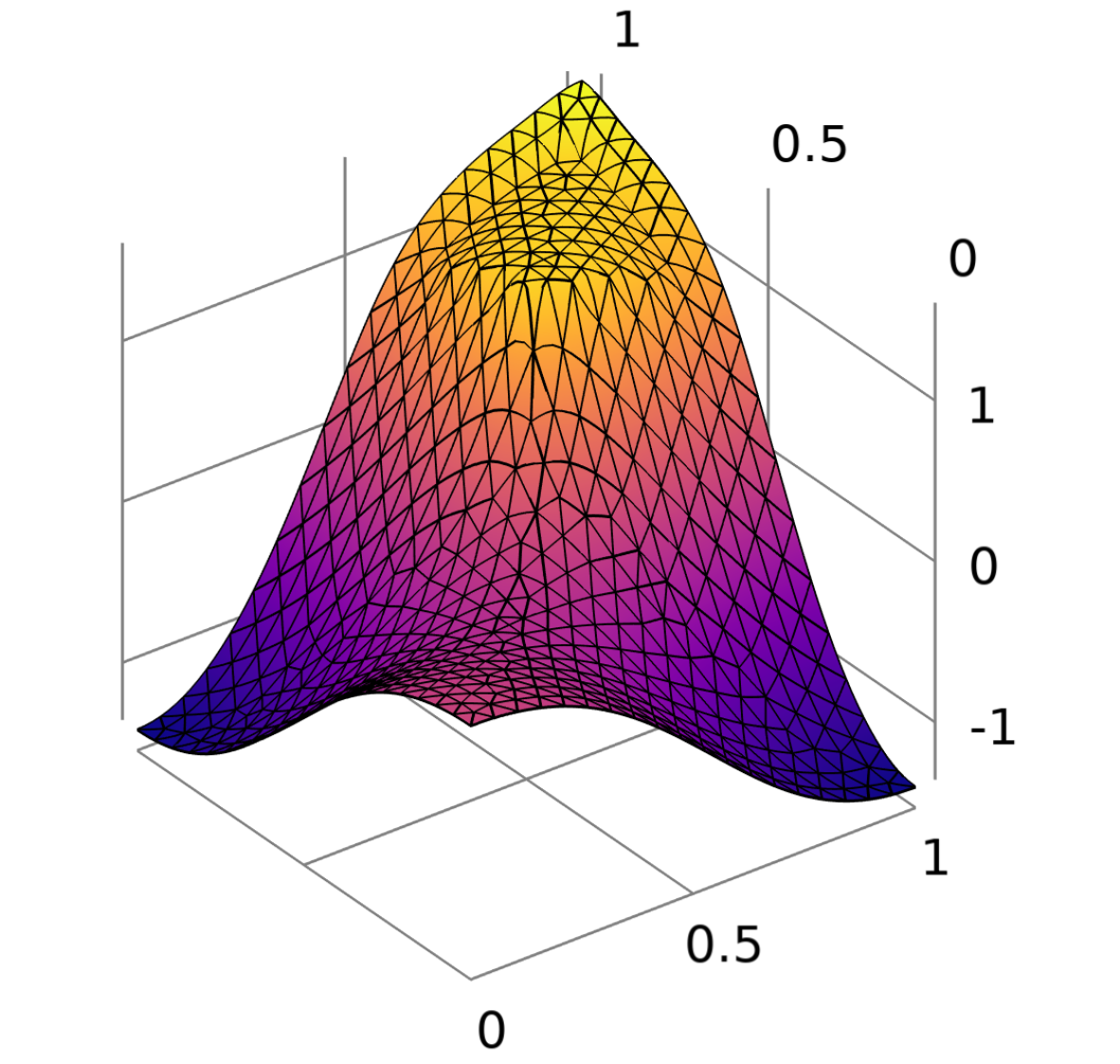}\includegraphics[width=5cm]{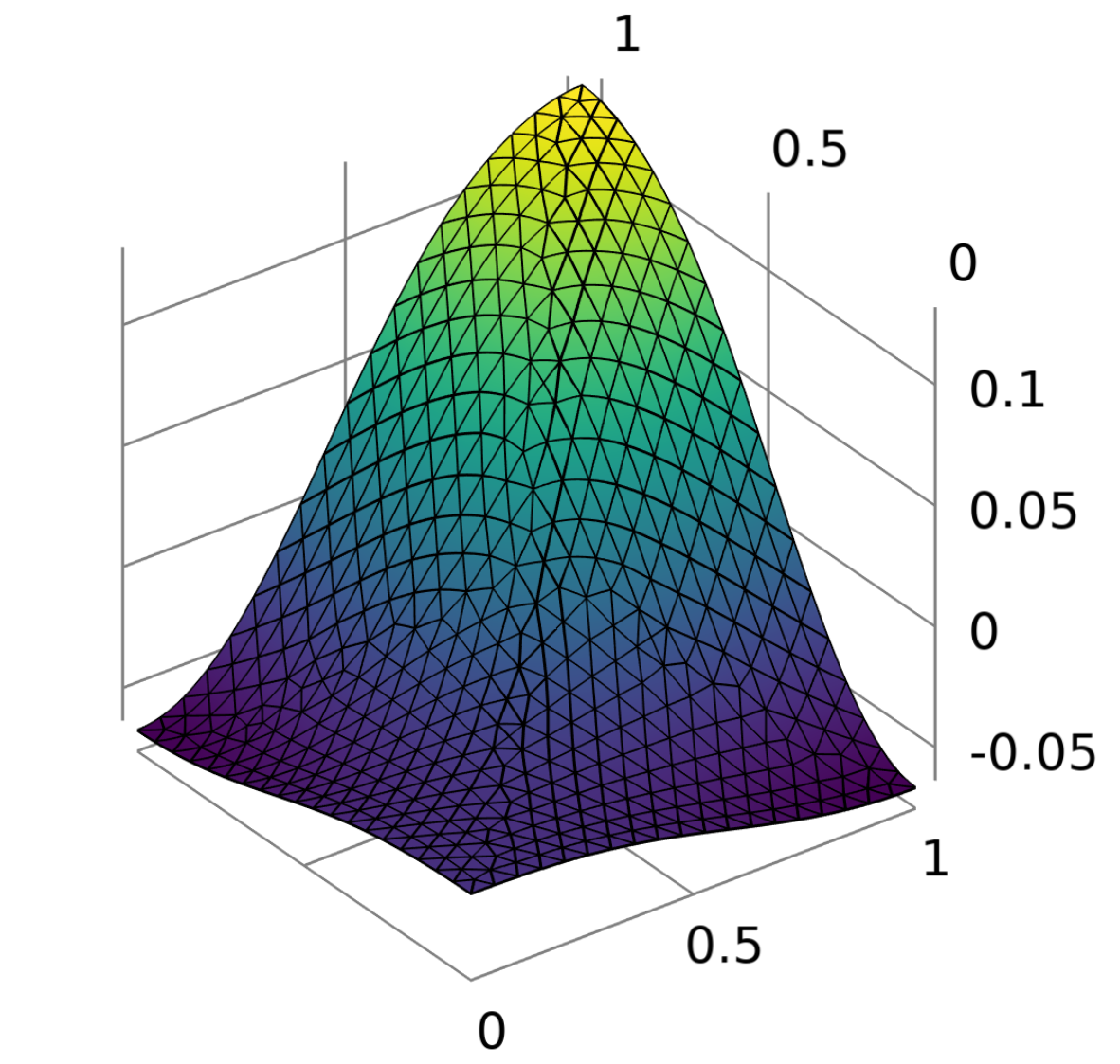}\includegraphics[width=5cm]{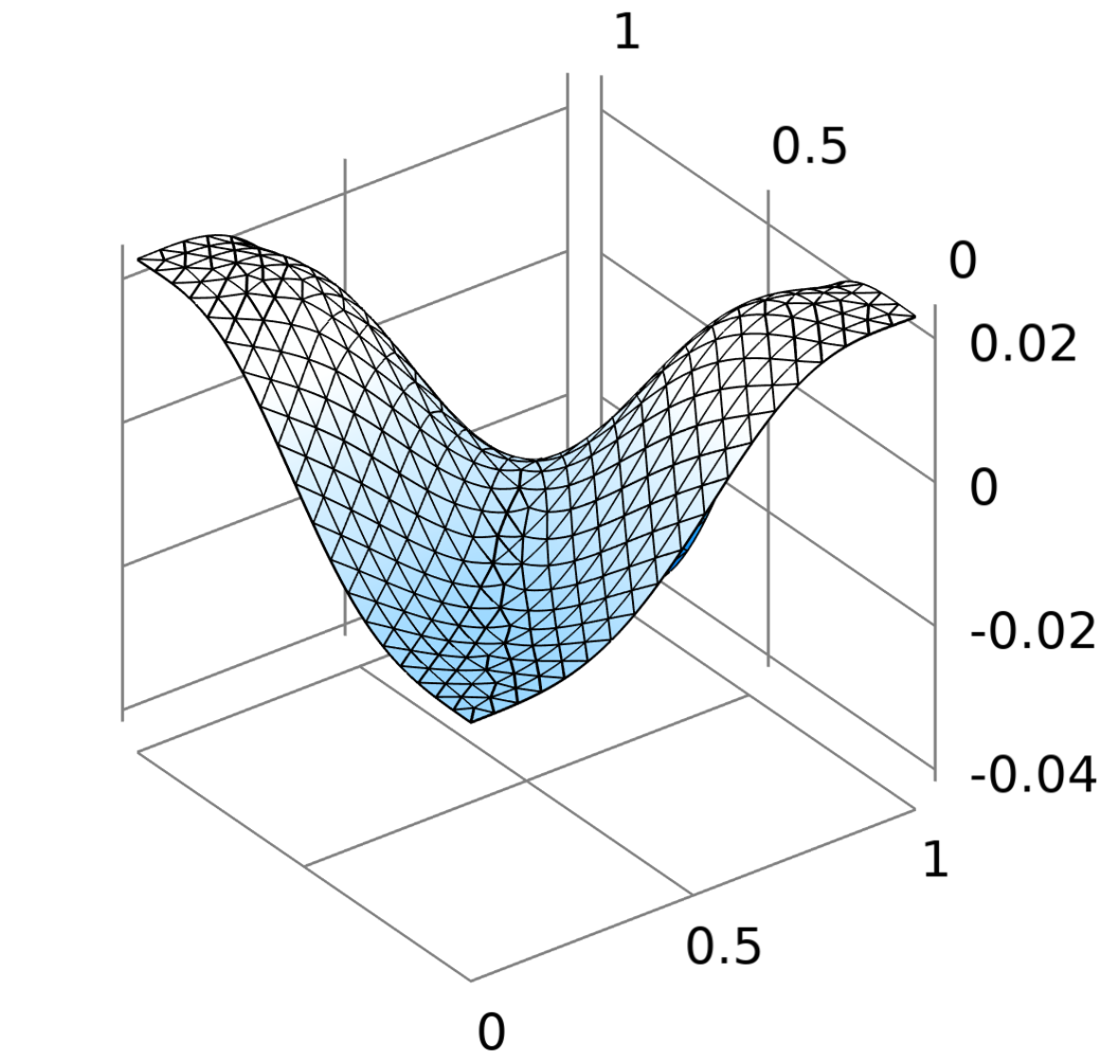}\caption{\label{fig:9}Optimal control, optimal state and adjoint state for
Variant B (left to right).}
\end{figure}

\textrm{Because $\mathbf{c}$ contains off-diagonal entries, the
coefficient is anisotropic. However, the matrix remains symmetric
positive definite, guaranteeing a unique solution. Using the Parametric
Sweep with $\gamma_{k}\in\{0,1,5,10\}$, we obtain the results presented
in Figure }\ref{fig:9}\textrm{ confirming that the directional derivative
along $\mathbf{b}=[1,1]$ vanishes on $\Omega_{C}$.}

\paragraph{Influence of finite element space}

What happens if we switch to first-order Lagrange elements ($P_{1}$,
piecewise linear polynomials)? Standard finite element theory predicts
a slightly larger discretization error, but a faster compute time
due to the reduced number of degrees of freedom.

\begin{figure}[t]
\includegraphics[width=5cm]{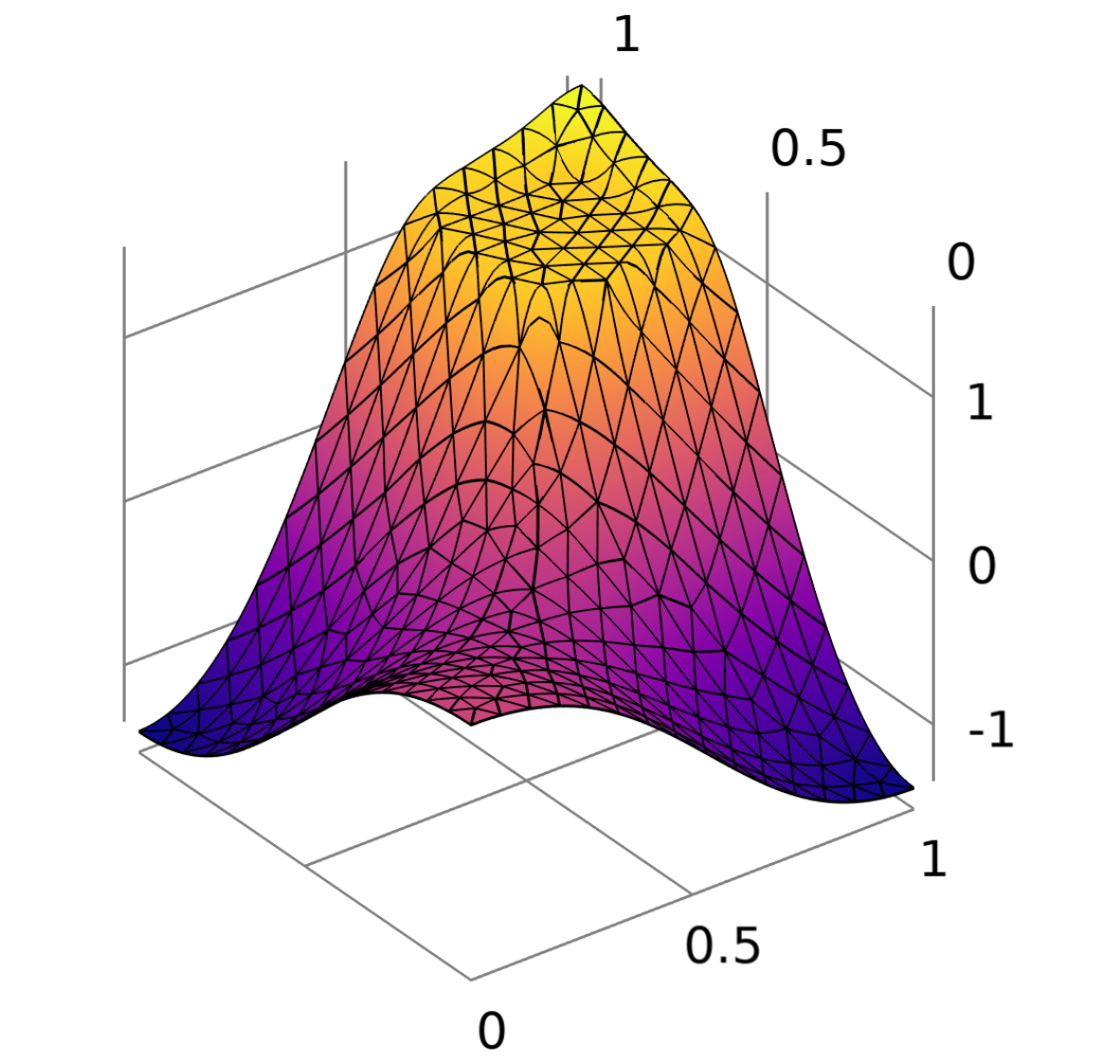}\includegraphics[width=5cm]{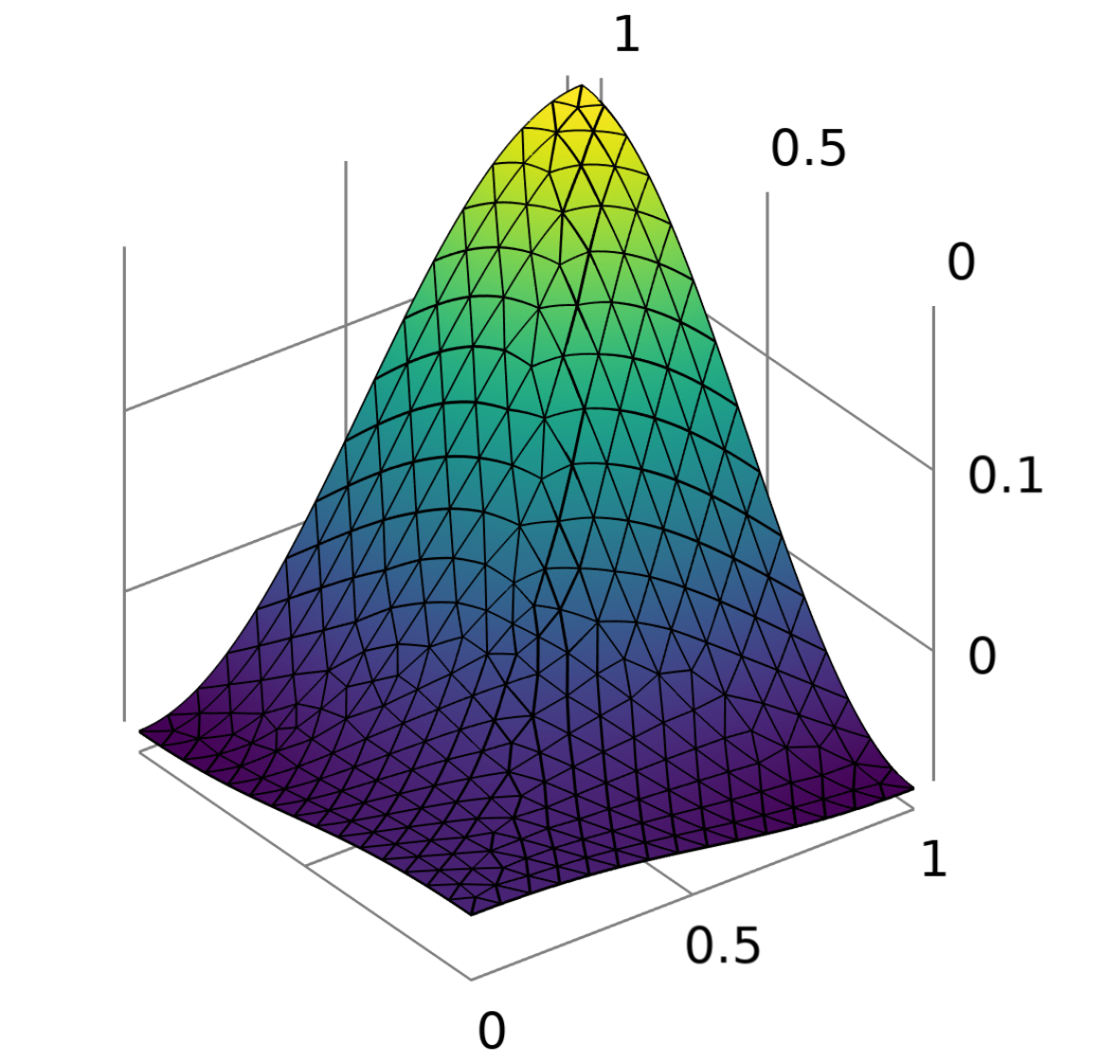}\includegraphics[width=5cm]{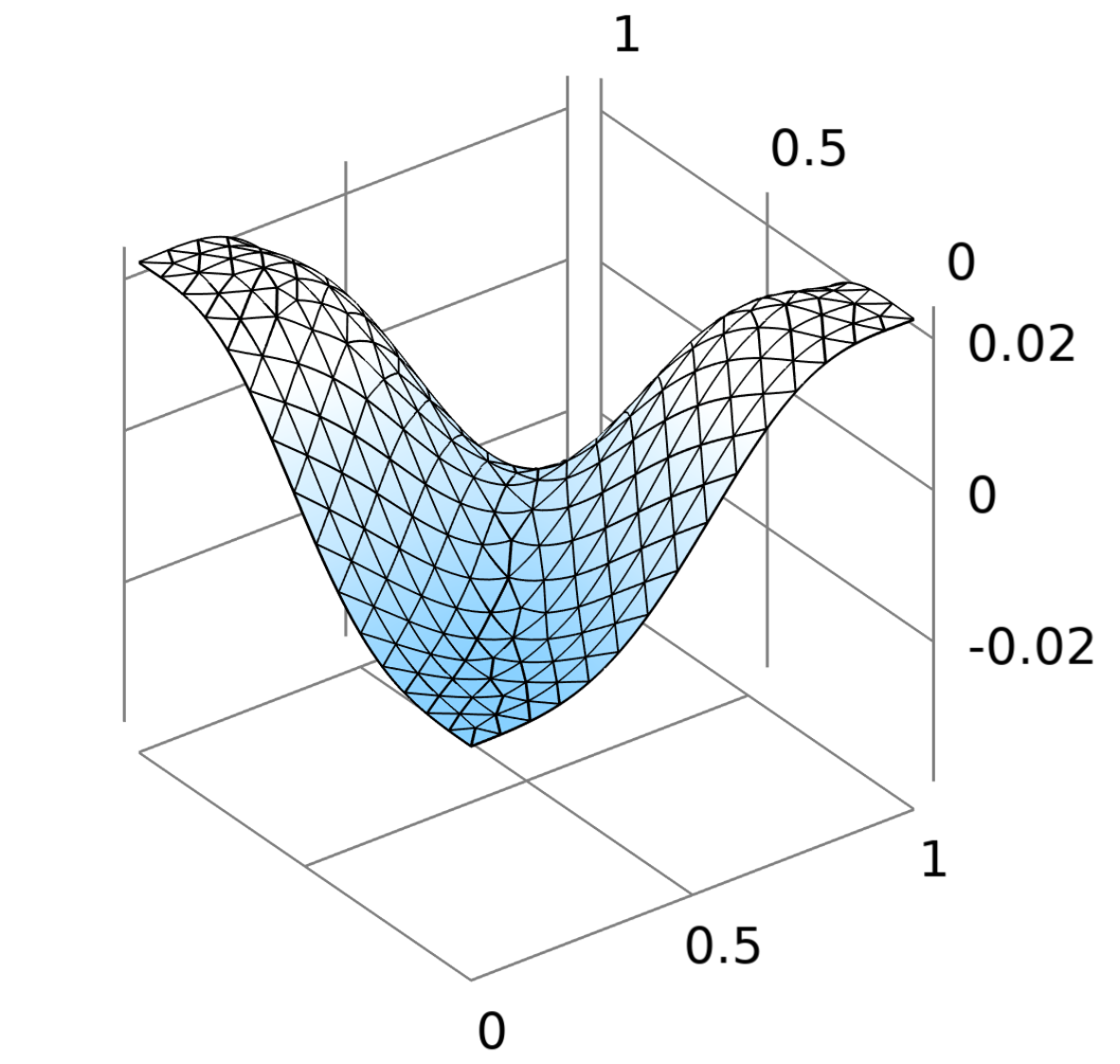}\caption{\label{fig:10}Optimal control, optimal state and adjoint state for
Variant B with Lagrange elements of order one (left to right).}
\end{figure}

Surprisingly, using $P_{1}$ elements for Variant B yields the exact
same solution as Variant A---that is, the control becomes completely
constant on $\Omega_{C}$ instead of remaining constant only along
the directional vector $\mathbf{b}$, see Figure \ref{fig:10}. Since
mathematical theory guarantees a unique solution, one of these numerical
solutions must be incorrect.

The origin of this effect lies in how continuous piecewise linear finite element functions interact with directional gradient penalization on an unstructured mesh. While a single directional condition $mathbf{b} \cdot \nabla w_h = 0$ on a triangle only restricts the admissible gradient direction rather than forcing $\nabla w_h = 0$ on that element alone, enforcing it strongly via large penalty weights across coupled $P_1$ elements on a non-aligned mesh can severely restrict the discrete control space and induce spurious flattening on $\Omega_C$. For a detailed analysis and proof of this phenomenon, we refer to  \citep{Deng2019a}.

\section{Conclusion and outlook\label{sec:Conclusion-and-outlook}}

In this paper, we presented a practical workflow for solving optimal
control problems governed by linear elliptic PDEs with $H^{1}(\Omega)$
controls in COMSOL Multiphysics. Adopting the indirect (optimize-then-discretize)
paradigm, we derived coupled three-field PDE systems for the state,
control, and adjoint state and implemented them using COMSOL's Coefficient
Form PDE interface. By combining integral penalty formulations with
path-following over increasing penalty parameters $\gamma_{k}$, both
box constraints and directional gradient constraints can be treated
reliably within a standard simulation environment. At the same time,
our results demonstrate that discretization choices remain critical:
in particular, low-order $P_{1}$ elements on unstructured meshes
can induce spurious flattening/constant-like behavior under strong penalization.

Future work will focus on extending this framework to nonlinear and
time-dependent PDE constraints, as well as real-world engineering applications.

\paragraph*{Transparency statement.}

The authors have no commercial connections with COMSOL AB, nor do
they hold any commercial interests in its products. Furthermore, this
research was not sponsored or funded by COMSOL AB.
\end{document}